\documentclass[12pt]{amsart}
\usepackage{graphicx} 
\usepackage[utf8]{inputenc}
\usepackage[T1]{fontenc}
\usepackage{relsize}
\usepackage{graphicx}
\usepackage{mathtools}
\usepackage{adjustbox}
\usepackage{amssymb,tikz}

\usepackage[margin=1in,marginparwidth=.7in]{geometry}

\usepackage[dvipsnames]{xcolor}
\usepackage{bbm}
\usepackage{tikz}
\usetikzlibrary{arrows}
\usetikzlibrary{shapes.geometric}
\usepackage{tikz-cd}
\usepackage{pgffor}
\usepackage{amssymb,amsmath,amsfonts,mathrsfs,amsthm}
\usepackage{enumitem}
\usepackage{adjustbox}
\usepackage{hyperref}
\usepackage{relsize}
\usepackage{graphicx}
\usepackage[font={small}]{caption}
\usepackage{float}
\usepackage{subcaption}
\usepackage{changepage}
\usepackage{changes}
\usepackage[toc]{appendix}
\usepackage{pgfplots}
\pgfplotsset{compat=1.7}
\usepackage{adjustbox}
\usepackage{varwidth}
\usepackage{chngcntr}
\usepackage{standalone}
\usepackage{tcolorbox}
\usepackage{mathtools}
\usepackage{rotating}
\usepackage{makecell}
\usepackage{stmaryrd}
\usepackage{wasysym}  % for full / new moon
\usepackage{bbm}
\usepackage{tikz}
\usetikzlibrary{knots}
\usetikzlibrary{arrows,decorations.markings}
\usepackage{mathdots}
\usetikzlibrary{decorations.pathreplacing}

\usepackage{subfiles}
\graphicspath{{images/}}

\definecolor{lightgray}{rgb}{.85,.85,.85}

\newtheorem{theorem}{Theorem}[section]
\newtheorem{lemma}[theorem]{Lemma}
\newtheorem{proposition}[theorem]{Proposition}
\newtheorem{corollary}[theorem]{Corollary}

\theoremstyle{remark}
\newtheorem{example}[theorem]{Example}

\theoremstyle{remark}
\newtheorem{remark}[theorem]{Remark}

\theoremstyle{definition}
\newtheorem{definition}[theorem]{Definition}

\theoremstyle{remark}
\newtheorem{rmk/}{Remark}

\usetikzlibrary{arrows.meta,calc,decorations.markings,math,arrows.meta}
\newcommand{\Q}{\mathbb{Q}}
\newcommand{\Z}{\mathbb{Z}}

\renewcommand{\u}[1]{\underline{#1}}
\renewcommand{\b}[1]{\overline{#1}}
\newcommand{\til}[1]{\widetilde{#1}}
\renewcommand{\o}{\otimes}

\newcommand{\spinc}{\operatorname{spin}^c}
\newcommand{\Spinc}{\operatorname{Spin}^c}
\newcommand{\V}{\operatorname{Vert}}
\newcommand{\edge}{\text{---}\,}
\newcommand{\Zhat}{\widehat{Z}}
\newcommand{\Deltahat}{\widehat{D}}
\newcommand{\Deltahathat}{
  \widehat{\vphantom{\rule{0pt}{10pt}}\smash{\widehat{D}}}
}
\newcommand{\Deltatil}{\til{D}}

\newcommand{\Zhathat}{\widehat{\vphantom{\rule{5pt}{10pt}}\smash{\widehat{Z}}\,}\!}
\newcommand{\mf}[1]{\mathfrak{#1}}

\newcommand{\K}{\mathbbm{k}}

\newcommand{\tori}{\mathcal{T}}
\newcommand{\Aut}{\operatorname{Aut}}

\title{Diffeomorphisms and invariants of plumbed $3$-manifolds}
\author{}

\begin{document}

\begin{abstract}
Plumbed $3$-manifolds provide a convenient combinatorial framework for defining and computing $3$-manifold invariants. We establish an extension of Neumann's calculus for negative definite plumbings, proving that the action of any orientation-preserving self-diffeomorphism on $\spinc$ structures is induced by a plumbing graph automorphism and $\spinc$ conjugation. As a corollary, this implies that lattice cohomology and the GPPV $q$-series are well-defined topological invariants. 

For negative definite plumbings, we establish a relation between the $d$-invariant from Heegaard Floer homology and the $\Zhat$ invariant and the weighted graded root from \cite{AJK} for rational and weakly elliptic plumbings respectively.
\end{abstract}

\author[R. Akhmechet]{Rostislav Akhmechet}
\address{Department of Mathematics, University of Southern California, Los Angeles CA 90089}
\email{\href{mailto:akhmeche@usc.edu}{akhmeche@usc.edu}}
\author[V. Krushkal]{Vyacheslav Krushkal}
\address{Department of Mathematics, University of Virginia, Charlottesville VA 22904-4137}
\email{\href{mailto:krushkal@virginia.edu}{krushkal@virginia.edu}}

\maketitle

\section{Introduction}

This paper concerns several recent constructions of invariants of plumbed $3$-manifolds with a $\spinc$ structure. Specific examples include the $\Zhat$ $q$-series, due to Gukov-Pei-Putrov-Vafa  \cite{GPPV}, lattice (co)homology, introduced by N\'{e}methi \cite{Nem_On_the, Nem_Lattice_cohomology} building on work of Ozsv{\'a}th and Szab{\'o} \cite{OS-on_the_Floer}, and the $\Zhathat$ two-variable series defined in \cite{AJK}.

Plumbed manifolds and their $\spinc$ structures are conveniently encoded by the plumbing graph.  We restrict to the class of \emph{negative definite plumbed $3$-manifolds}, reviewed in Section \ref{sec:plumbed manifolds}. Such a manifold $Y=Y(\Gamma)$ is built from a finite weighted tree $\Gamma$ whose adjacency matrix is negative definite. 
Work of Neumann \cite{Neumann_calculus} implies that if $\Gamma$ and $\Gamma'$ are negative definite plumbing trees such that there is a diffeomorphism between $Y(\Gamma)$ and $Y(\Gamma')$, then $\Gamma$ and $\Gamma'$ are related by a finite sequence of so-called \emph{Neumann moves} (Figure \ref{fig:Neumann moves neg def}). Each Neumann move represents a diffeomorphism. However, as noted in \cite[Appendix A]{AJP}, Neumann moves alone do not suffice to recover the action on $\spinc$ structures of an arbitrary orientation-preserving diffeomorphism between $Y(\Gamma)$ and $Y(\Gamma')$.

An invariant of a $3$-manifold $Y$ equipped with a $\spinc$ structure $\mf{s}\in \spinc(Y)$ is an object $I(Y,\mf{s})$ in a category $\mathcal{C}$, such that if $f\colon Y\to Y'$ is a diffeomorphism then $I(Y, \mf{s})$ and $I(Y', df(\mf{s}))$ are isomorphic in $\mathcal{C}$, where 
\[
df\colon \spinc(Y) \to \spinc(Y') 
\]
is the induced map on $\spinc$ structures. Unless otherwise stated, all manifolds are oriented and diffeomorphisms are understood to be orientation-preserving.  For instance, Heegaard Floer homology is an invariant in this sense \cite{JTZ} (though the properties established in \cite{JTZ} are actually much stronger).

Our main result shows that the action of self-diffeomorphisms on $\spinc$ structures is always achieved by graph symmetries and conjugation. Let $\Aut(\Gamma)$ denote the group of automorphisms of $\Gamma$ as a weighted tree. Each $\alpha\in \Aut(\Gamma)$ induces a diffeomorphism $f_\alpha$ of $Y(\Gamma)$ as in Lemma \ref{lem:f_alpha}. 

\begin{theorem}
\label{thm:main theorem}
    Let $\Gamma$ be a minimal negative definite plumbing tree, and let $f \colon Y(\Gamma) \to Y(\Gamma)$ be an orientation preserving diffeomorphism. Then there exists $\alpha\in \Aut(\Gamma)$ such that the induced map $df :\spinc(Y(\Gamma)) \to \spinc(Y(\Gamma))$ is equal to $d f_\alpha$ or to its composition with conjugation of $\spinc$ structures, $\b{d f_\alpha}$.
\end{theorem}

The following consequence is  proven in Section \ref{sec:a strategy for invariance}. 

\begin{corollary}
\label{cor:Zhathat is invariant}
  $\widehat Z$ is an invariant of negative definite plumbed $3$-manifolds equipped with a $\spinc$-structure. 
\end{corollary}

A two-variable series $\Zhathat_{Y(\Gamma), \mathfrak{s}}(t,q)$ was introduced in \cite{AJK}, assigned to a negative definite plumbed $3$-manifold $Y(\Gamma)$ and $\mathfrak{s}\in \spinc(Y(\Gamma))$. At $t=1$, it specializes to the $\Zhat_{Y(\Gamma),\mathfrak{s}}(q)$ series introduced in \cite{GPPV}. Conjugation of $\spinc$ structures inverts $t$, that is  $\Zhathat_{Y(\Gamma), \mathfrak{\b{s}}}(t,q) = \Zhathat_{Y(\Gamma), \mathfrak{s}}(t^{-1},q)$. It follows from Theorem \ref{thm:main theorem} that the average 
\[
\frac{1}{2} \left(\Zhathat_{Y(\Gamma), \mathfrak{s}}(t,q) + \Zhathat_{Y(\Gamma), \mathfrak{\b{s}}}(t,q) \right)
\]
is an invariant of $(Y(\Gamma), \mathfrak{s})$.

\begin{remark}
It follows from the equivalence of lattice homology with Heegaard Floer homology \cite{Zemke_equivalence} and naturality of Heegaard Floer homology \cite{JTZ} that lattice homology is an invariant of negative definite plumbed $3$-manifolds equipped with a $\spinc$-structure. 
As in Corollary \ref{cor:Zhathat is invariant}, Theorem \ref{thm:main theorem} also implies invariance of lattice (co)homology.
\end{remark}

There are related constructions for plumbed knot complements, see for instance \cite{GM, OSS_knots,AJP}. Extending our results to the knot complement setting is outside the scope of this paper. It would also be interesting to consider generalizations of $\spinc$ structures in the context of higher rank $\Zhat$ and generalizations as studied in \cite{Park_higher_rank, Moore_Tarasca, Moore_Tarasca_gluing}, as well as other $t$-refinements \cite{Ri, Pei} of $\Zhat$ that have appeared in the literature. 

In Section \ref{sec:relationships with d invt} we establish a relation between the $d$-invariant from Heegaard Floer homology and the weighted graded root from \cite{AJK} for weakly elliptic plumbings, see Theorem \ref{thm: Deltatil}. For rational plumbings, the relation holds for the $\Zhat$ invariant (Theorem \ref{thm:til Delta for rational}); this is of interest in particular because of the a priori different nature of the Floer-theoretic $d$-invariant, and of the $\Zhat$ invariant which can be used to recover quantum invariants of $3$-manifolds. Relationships between the $d$-invariant and the leading power of $\Zhat$ were studied in \cite{cobordism_invts, Delta_invts, learning_topological_features}. 

\subsection{Acknowledgements}
We thank Peter Johnson, Sunghyuk Park, Francis Bonahon, and Josef Svoboda for helpful discussions. RA was supported in part by Simons Foundation Collaboration Grant New Structures in Low-Dimensional Topology. VK was supported in part by NSF grant DMS-2405044.

\subsection{AI disclosure} We developed main ideas for the analysis of diffeomorphisms of plumbed $3$-manifolds, and in particular for the proof of Theorem \ref{thm:main theorem}. AI models, primarily ChatGPT, were used for writing down detailed arguments  and for literature search. The results on the relations with the $d$-invariant in Section \ref{sec:relationships with d invt} were developed in discussions with ChatGPT. 
\tableofcontents

\section{Background}

\subsection{Plumbed manifolds}
\label{sec:plumbed manifolds}
A \emph{plumbing tree} is a finite weighted tree $\Gamma$. Its set of vertices is denoted $\V(\Gamma)$. For $v\in \V(\Gamma)$, let $m_v$ be its weight (sometimes called its framing) and let $\delta_v$ be its degree (valency). 
Let $M = M(\Gamma)$ be the $s\times s$ matrix, where $s= \vert \V(\Gamma) \vert$, given by
\[
M_{u,v}=
\begin{cases}
    m_v & \text{ if } u=v,\\
    1 & \text{ if } u\neq v \text{ and $u$ and $v$ are adjacent},\\
    0 & \text{ otherwise.}
\end{cases}
\]
We say $\Gamma$ is \emph{negative definite} if $M$ is negative definite. There is an associated $4$-manifold $X=X(\Gamma)$ obtained by plumbing disk bundles over $S^2$ according to $\Gamma$. There is also an associated $3$-manifold $Y=Y(\Gamma) = \partial X$, which we now describe in detail following \cite[Section 1]{Neumann_calculus}; see also \cite[Section 3.3.3]{Nemethi_normal_surface}.

For $d\geq 1$, let $B(d)$ be an oriented $2$-sphere $S^2$ with $d$ open disks removed, and let $E(d) := B(d) \times S^1$ be the $S^1$-bundle over $B(d)$. Note that $\partial E(d)$ consists of $d$ tori.  For a component $T\subset \partial E(d)$, let $\mu_T \subset T$ be the oriented curve given by the boundary circle of $B(d)$ which lies on $T$. For a point $p\in \mu_T$, let $\lambda_T = \{p\}\times S^1$ be the fiber over $p$, and set $\beta_T = \mu_T - n_T \lambda_T$ for some choice of $n_T\in \Z$ (which is omitted from the notation). The curves $(\beta_T, \lambda_T)$ give a parameterization\footnote{That is, a choice of diffeomorphism $S^1\times S^1 \to T$.}  of $T$.

For $n\in \Z$, denote by $E(d,n)$ the $S^1$-bundle over $B(d)$ whose total space is $E(d)$ and whose boundary tori are parameterized as above, subject to the condition that $\sum_T n_T = n$. Note that any two such choices of $\{n_T\}_T$ yield $S^1$-bundles which are isomorphic as bundles with parameterized boundary, and $E(d,n)$ is the $S^1$-bundle over $B(d)$ with relative Euler number~$n$. We also set $E(0,n)$ to be the $S^1$-bundle over $S^2$ with Euler number $n$.

For $v\in \V(\Gamma)$, set 
\[
E(v):= E(\delta_v, m_v).
\]
Edges incident to $v$ are in bijection with boundary circles of $B(\delta_v)$. If $e$ is an edge incident to $v$, let $T_{v,e} \subset \partial E(v)$ be the boundary component corresponding to $e$.
For an edge $e$ of $\Gamma$ joining vertices $v$ and $w$, glue $T_{v,e} \subset \partial E(v)$ to $T_{w,e} \subset E(w)$ via 
\[
J:=\begin{pmatrix}
    0  & 1 \\
    1 & 0 
\end{pmatrix}.
\]
Note that this gluing matrix is with respect to the fixed parameterizations of each boundary torus. Then $Y(\Gamma)$ is the closed $3$-manifold obtained by gluing boundary tori in the disjoint union $\displaystyle
\coprod_{v\in \V(\Gamma)} E(v)$ over all edges in $\Gamma$. 

\begin{remark}
    The manifold $Y(\Gamma)$ may also be constructed by Dehn surgery on the framed link obtained by replacing each vertex of $\Gamma$ by an unknot and Hopf-linking unknots corresponding to adjacent vertices. The framing of each unknot is the framing of its corresponding vertex. See \eqref{eq:plumbing link ex} for an example.
\end{remark}

Every edge in $\Gamma$ corresponds to a torus in $Y$, which is necessarily separating. The tori associated to two edges that are incident to a degree $2$ vertex $v$ are isotopic in $Y$ since they cobound a thickened torus $E(v) \cong S^1\times S^1 \times [0,1]$.

\begin{definition}
    An oriented $3$-manifold is negative definite if it is diffeomorphic\footnote{We remind the reader that all diffeomorphisms are assumed to be orientation-preserving unless otherwise stated.} to $Y(\Gamma)$ for some negative definite plumbing tree $\Gamma$.
\end{definition}

    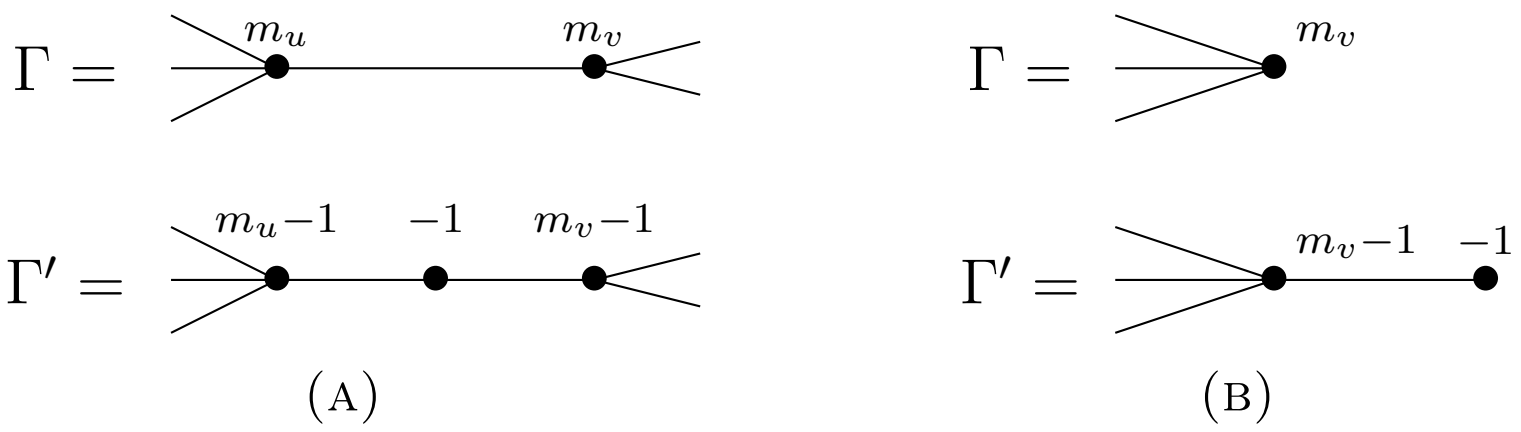
\begin{figure}
\centering
\subcaptionbox{\label{fig:type a}}[.3\linewidth]{\begin{tikzpicture}[scale=.7]

\draw (-1.5,0) --++ (-1,.5);
\draw (-1.5,0) --++ (-1,0);
\draw (-1.5,0) --++ (-1,-.5);

\draw (-1.5,0) -- (1.5,0);

\draw (1.5,0) --++ (1,.25);
\draw (1.5,0) --++ (1,-.25);

\node at (-1.5,0)  {$\bullet$};
\node at (1.5,0)  {$\bullet$};

\node[above] at (-1.5,0) {$\mathsmaller{m_u}$};

\node[above] at (1.5,0) {$\mathsmaller{m_v}$};

\node at (-3.5,0) {$\Gamma  =$};

%%%%%%%%%%%%%%%%%%%%%%%%%%%%%%%%%%%%%%%%%%%
%%%%%%%%%%%%%%%%%%%%%%%%%%%%%%%%%%%%%%%%%%%

\begin{scope}[shift = {(0,-2)}]

\draw (-1.5,0) --++ (-1,.5);
\draw (-1.5,0) --++ (-1,0);
\draw (-1.5,0) --++ (-1,-.5);

\draw (-1.5,0) -- (1.5,0);

\draw (1.5,0) --++ (1,.25);
\draw (1.5,0) --++ (1,-.25);

\node at (-1.5,0) {$\bullet$};
\node at (0,0) {$\bullet$};
\node at (1.5,0) {$\bullet$};

\node[above] at (-1.5,.2) {$\mathsmaller{m_u - 1}$};
\node[above] at (0,.2) {$\mathsmaller{-1}$};
\node[above] at (1.5,.2) {$\mathsmaller{m_v  -1}$};

\node at (-3.5,0) {$\Gamma' =$};
\end{scope}
\end{tikzpicture}}
\hskip2em
\subcaptionbox{ \label{fig:type_b}}[.3\linewidth]{\begin{tikzpicture}[scale=.7]

\node (n) at (0,0) {$\bullet$};

\draw (0,0) --++ (-1.5,.5);
\draw (0,0) --++ (-1.5,0);
\draw (0,0) --++ (-1.5,-.5);

\node[above right] at (n) {$\mathsmaller{m_v}$};
\node at (-2.4,0) {$\Gamma  =$};

%%%%%%%%%%%%%%%%%%%%%%%%%%%%%%%%%%%

\begin{scope}[shift= {(0,-2)}]
\node (n) at (0,0) {$\bullet$};
\node (r) at (2,0) {$\bullet$};

\draw (0,0) --++ (-1.5,.5);
\draw (0,0) --++ (-1.5,0);
\draw (0,0) --++ (-1.5,-.5);

\draw (0,0) --++ (2,0); 

\node[above right] at (n) {$\mathsmaller{m_v - 1}$};
\node[above] at (r) {$\mathsmaller{-1}$};
\node at (-2.4,0) {$\Gamma' =$};
\end{scope}
\end{tikzpicture}}
\caption{The two Neumann moves relating negative definite plumbing trees yielding diffeomorphic $3$-manifolds.}\label{fig:Neumann moves neg def}
\end{figure}

\begin{theorem}[\cite{Neumann_calculus}]
    Two negative definite plumbing trees $\Gamma$ and $\Gamma'$ represent diffeomorphic oriented
$3$-manifolds if and only if they can be related by a finite sequence of type (a) and (b) Neumann
moves shown in Figure \ref{fig:Neumann moves neg def}. 
\end{theorem}

\begin{definition}
    A \emph{high valency} vertex is a vertex $v\in \V(\Gamma)$ with $\delta_v\geq 3$; otherwise we say $v$ is \emph{low valency}. We say $\Gamma$ is \emph{minimal} if any vertex $v$ with $m_v = -1$ is high valency.  Any negative definite plumbing tree can be put into minimal form by repeatedly applying Neumann moves. (We treat $S^3$, given by a degree zero vertex with framing $-1$, as a special case.)

A \emph{bridge} is a path in $\Gamma$ connecting two high-valency vertices through degree two vertices, shown in \eqref{eq:bridge}. A \emph{leg} is a path in $\Gamma$ connecting a high-valency vertex to a leaf through degree two vertices, shown in \eqref{eq:leg}.
\end{definition}

\begin{align}
     & {\begin{tikzpicture}[baseline={([yshift=-.5ex]current bounding box.center)}]
        \node at (0,0) {$\bullet$};
         \node at (1,0) {$\bullet$}; 
          \node at (2,0) {$\bullet$};
 \node at (3,0) {$\cdots$};
  \node at (4,0) {$\bullet$};
          \node at (5,0) {$\bullet$};
        \draw (0,0) -- (2.5,0);
        \draw (5,0) -- (3.5,0);
         \draw (0,0) --++ (-1,-.5);
          \draw (0,0) --++ (-1,.5);
           \draw (5,0) --++ (1,.5);
            \draw (5,0) --++ (1,-.5);
            \node[above] at (0,0) {$u$};
            \node[above] at (1,0) {$v_1$};
              \node[above] at (2,0) {$v_2$};
            \node[above] at (4,0) {$v_k$};
            \node[above] at (5,0) {$w$};
            \node at (-.75,.1) {$\vdots$};
            \node at (5.75,.1) {$\vdots$};
    \end{tikzpicture}
    } \label{eq:bridge} \\[1em] 
       & 
       {
       \begin{tikzpicture}[baseline={([yshift=-.5ex]current bounding box.center)}]
        \node at (0,0) {$\bullet$};
         \node at (1,0) {$\bullet$}; 
          \node at (2,0) {$\bullet$};
 \node at (3,0) {$\cdots$};
  \node at (4,0) {$\bullet$};
        \draw (0,0) -- (2.5,0);
        \draw (4,0) -- (3.5,0);
         \draw (0,0) --++ (-1,-.5);
          \draw (0,0) --++ (-1,.5);
    \node[above]  at (0,0) {$u$};
    \node[above]  at (1,0) {$v_1$};
     \node[above]  at (2,0) {$v_2$};
      \node[above]  at (4,0) {$v_k$};
      \node at (-.75,.1) {$\vdots$};
    \end{tikzpicture}
    }
  \label{eq:leg}
\end{align}

Given $a\in \Z$, set \begin{equation}
\label{eq:vertex matrix}
H_a: = 
\begin{pmatrix}
    -1 & 0 \\
    -a & 1
\end{pmatrix}.
\end{equation}
For $b_1, \ldots, b_k \in \Z$, consider the continued fraction
\[
[b_1, b_2, \ldots, b_k] := 
b_1 -\cfrac{1}{b_2 - \cfrac{1}{ \ddots - \cfrac{1}{b_k}}}
\]
Define the following numbers recursively
\begin{align}
\begin{aligned}
\label{eq:recursive numbers}
    P_{-1} &= 0,  & P_0 &= 1,  & P_{i+1} &= b_{i+1} P_i - P_{i-1}, \\
    Q_{-1} &= -1, & Q_0 &= 0, & Q_{i+1} &= b_{i+1} Q_i - Q_{i-1}. 
    \end{aligned}
\end{align}
By \cite[Lemma 5.2]{Neumann_calculus},
\begin{equation}
    \label{eq:ratio is continued fraction}
    \dfrac{P_k}{Q_k} = [b_1,\ldots, b_k].
\end{equation}
Moreover, by \cite[Lemma 5.3]{Neumann_calculus}, if $v_1 \edge \cdots \edge v_k$ are the low-valency vertices along a bridge as in \eqref{eq:bridge} or a leg as in \eqref{eq:leg}, then 
\begin{equation}
\label{eq:bridge or leg matrix}
J H_{m_k} J \cdots J H_{m_1} J = \begin{pmatrix}
    Q_k & P_k  \\
    -Q_{k-1} & -P_{k-1} 
\end{pmatrix}
\end{equation}
with $b_i = - m_{v_i}$. Given a bridge or a leg $\u{b} = (v_1, \ldots, v_k)$, we let $H_{\u{b}}$ denote the matrix in \eqref{eq:bridge or leg matrix}. Note that $J^{-1} = J$ and $H_a^{-1} = H_a$, so that
\[
H_{\u{b}}^{-1} 
= J H_{m_1} J \cdots J H_{m_k} J
\]
is the matrix assigned to reading the leg or bridge in the reverse direction.

The following will be useful later.
\begin{lemma}
    \label{lem:continued fractions}
     Suppose $b_1, \ldots, b_k, b_1', \ldots, b_l' \geq 2$.
     \begin{enumerate}
         \item If $[b_1, \ldots, b_k] = [b_1', \ldots, b_l']$, then $k=l$ and $b_i  = b_i'$ for $1\leq i \leq k=l$. \label{item:continued fractions uniqueness}
         \item $[b_1, \ldots, b_k] > 1$. \label{item:continued fraction >1}
     \end{enumerate}
\end{lemma}

\subsection{\texorpdfstring{$\Spinc$}{Spinc}-structures}
\label{sec:spinc structures}
Our main focus is on the action of diffeomorphisms of $Y(\Gamma)$, for negative definite $\Gamma$, on the set of $\spinc$-structures $\spinc(Y(\Gamma))$. We follow Turaev's \cite{Turaev} convention, where $\spinc$ structures are nowhere-vanishing vector-fields up to an appropriate equivalence.
For convenience, order the vertices of $\Gamma$ by $v_1, \ldots, v_s$. 

Consider a planar embedding of $\Gamma$.
Fix a link of unknots $L(\Gamma)\subset S^3$ representing $\Gamma$, where as usual every vertex corresponds to an unknot and any two adjacent vertices give rise to a Hopf link. All components of $L(\Gamma)$ are oriented and adjacent components have linking number $+1$; see \eqref{eq:plumbing link ex} for an example of these conventions. Let $E(\Gamma) = S^3\setminus \nu(L(\Gamma))$ denote the complement of a tubular neighborhood of $L(\Gamma)$. For $v\in \V(\Gamma)$, let $L_v$ be the unknot component of $L(\Gamma)$ corresponding to $v$ and let $\mu_v \subset E(\Gamma)$ be its oriented meridian linking $L_v$ positively. We have a fixed isomorphism $H_1(E(\Gamma),\Z) \cong \Z^s$ sending the $i$-th meridian to the $i$-th standard basis vector.
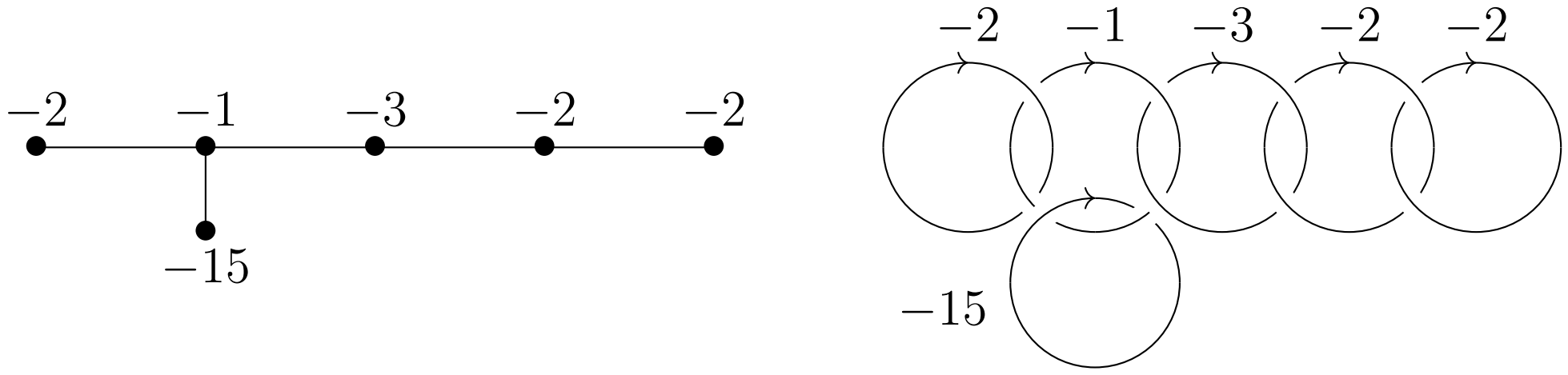
\begin{equation}
    \label{eq:plumbing link ex}
    \begin{aligned}
        \begin{tikzpicture}[scale=.7]
\node (m) at (0,0) {$\bullet$};
\node (r) at (2,0) {$\bullet$};
\node (l) at (-2,0) {$\bullet$};
\node (b) at (0,-1) {$\bullet$};
\node (s) at (4,0) {$\bullet$};
\node (t) at (6,0) {$\bullet$};

\draw (-2,0) --++ (8,0);
\draw (0,0) --++ (0,-1);

\node[above] at (m) {$-1$};
\node[above] at (r) {$-3$};
\node[above] at (l) {$-2$};
\node[below] at (b) {$-15$};
\node[above] at (s) {$-2$};
\node[above] at (t) {$-2$};

%%%%%%%%%%%%%%%%%%%%%%%%%%%%%%
%%%% LINK %%%%%%%%%%%%%%%%%%%%
%%%%%%%%%%%%%%%%%%%%%%%%%%%%%%
\begin{scope}[shift={(10,0)}]

\draw (.5,1) arc (90:180:1 and 1);

\draw[preaction={draw, line width=6pt, white}]
    (0,0) arc (0:180:1 and 1);

\draw (-2,0) arc (180:360:1 and 1);

\draw (1.5,-1.6) arc (0:90:1 and 1);

\draw[preaction={draw, line width=6pt, white}]
    (.5,-1) arc (270:360:1 and 1);

\draw[preaction={draw, line width=6pt, white}]
    (1,0) arc (180:360:1 and 1);

\draw[preaction={draw, line width=6pt, white}]
    (2.5,0) arc (180:360:1 and 1);

\draw[preaction={draw, line width=6pt, white}]
    (4,0) arc (180:360:1 and 1);

\draw[preaction={draw, line width=6pt, white}]
    (-.5,0) arc (180:270:1 and 1);

\draw[preaction={draw, line width=6pt, white}]
    (.5,-.6) arc (90:180:1 and 1);

\draw (-.5,-1.6) arc (180:360:1 and 1);

\draw[preaction={draw, line width=6pt, white}]
    (6,0) arc (0:180:1 and 1);

\draw[preaction={draw, line width=6pt, white}]
    (4.5,0) arc (0:180:1 and 1);

\draw[preaction={draw, line width=6pt, white}]
    (3,0) arc (0:180:1 and 1);

\draw[preaction={draw, line width=6pt, white}]
    (1.5,0) arc (0:90:1 and 1);

% Small right-facing arrow at the top of each circle.
% These paths are invisible; only the arrowheads are drawn.
\foreach \x/\y in {-1/1, .5/1, 2/1, 3.5/1, 5/1, .5/-.6} {
    \path[
        decoration={
            markings,
            mark=at position .5 with {\arrow{>}}
        },
        postaction={decorate}
    ] ({\x-.2},\y) -- ({\x+.2},\y);
}

\node[above] at (-1,1) {$-2$};
\node[above] at (2,1) {$-3$};
\node[above] at (3.5,1) {$-2$};
\node[above] at (5,1) {$-2$};
\node[above] at (.5,1) {$-1$};
\node[below] at (-1.3,-1.5) {$-15$};

\end{scope}
\end{tikzpicture}
    \end{aligned}
\end{equation}

We have 
\begin{equation}
\label{eq:spinc identification}
\spinc(Y(\Gamma))\cong \dfrac{m+2\Z^s}{2M\Z^s},
\end{equation}
and we denote this latter set by $\spinc(\Gamma)$. If $x\in m+2\Z^s$, let $[x]\in \spinc(\Gamma)$ denote its equivalence class. There is a \emph{conjugation} involution on $\spinc(Y(\Gamma))$, written $\mf{s} \mapsto \b{\mf{s}}$. Conjugation on the right-hand side of \eqref{eq:spinc identification} is given by negation, $[x]\mapsto [-x]$.

Let us explain this identification, following \cite[Chapter VI]{Turaev}; see \cite[Section 4.2]{GM} for another approach. The Chern class $c:\spinc(E(\Gamma)) \to H_1(E(\Gamma),\Z)$ is injective. Using the  identification $H_1(E(\Gamma),\Z) \cong \Z^s$, $c$ gives a natural identification of $\spinc(E(\Gamma))$ with the set of \emph{charges}, $u + \delta + 2\Z^s \subset \Z^s$, where $u = (1,1, \ldots, 1) \in \Z^s$; see \cite[VI.1]{Turaev}. Gluing distinguished $\spinc$-structures of solid tori gives a surjection 
\[
u + \delta + 2\Z^s \cong \spinc(E(\Gamma)) \twoheadrightarrow \spinc(Y(\Gamma)),
\]
with two elements of $u + \delta + 2\Z^s$ mapping to the same element of $\spinc(Y(\Gamma))$ if and only if they differ by $2Mx$ for some $x\in \Z^s$, giving an identification $\frac{u + \delta + 2\Z^s}{2M\Z^s} \xrightarrow{\cong} \spinc(Y(\Gamma))$ (note that conjugation does not correspond to negation in this identification). Finally, $\frac{u + \delta + 2\Z^s}{2M\Z^s} \cong \frac{m + 2\Z^s}{2M\Z^s}$ by $[x] \mapsto [x-u-Mu]$.

Let $\Aut(\Gamma)$ be the group of automorphisms of $\Gamma$ as a weighted graph.
Every  $\alpha \in \Aut(\Gamma)$ naturally induces a bijection $\alpha_* : \spinc(\Gamma) \to \spinc(\Gamma)$, defined as follows. View $\alpha$ as a permutation of $\{1, \ldots, s\}$ and define the bijection $\Z^s \to \Z^s$ (still denoted $\alpha$) by $(x_1, \ldots, x_s) \mapsto (x_{\alpha^{-1}(1)}, \ldots, x_{\alpha^{-1}(s)})$.  Then $\alpha_*$ is defined by $\alpha_*([x]) = [\alpha(x)]$.

\begin{lemma} \label{lem:f_alpha}
For any $\alpha\in \Aut(\Gamma)$, there is a diffeomorphism $f_\alpha$ of $S^3$, isotopic to the identity, such that $f_\alpha(L_v) = L_{\alpha(v)}$ and $f_\alpha(\mu_v) = \mu_{\alpha(v)}$ for all $v\in \V(\Gamma)$.
\end{lemma}
\begin{proof}
Any tree automorphism is a composition of branch swaps (fixing a vertex) and possibly the involution fixing the midpoint of the central edge of $\Gamma$ (if there is one). Each of these generators can be implemented by an isotopy of $L(\Gamma)$. Consider the graph $\Gamma$ embedded in the $xy$-plane, and the link constructed in its neighborhood in ${\mathbb R}^3$. A branch swap at a vertex $v$ may be implemented by shrinking the sub-link corresponding to a branch and sliding it along the unknot $L_v$. 
For the involution fixing the midpoint, an isotopy is given by rotation around the vertical axis passing through the midpoint of the center edge. 
\end{proof}

There are some choices involved in the above construction of $f_\alpha$. Any choice of $f_\alpha$ induces a self-diffeomorphism, with the same notation, $f_\alpha$ of $Y(\Gamma)$. Any two choices of $f_\alpha$ induce the same map on $\spinc$ structures by Lemma \ref{lem:Taylor} below.

\begin{lemma}
    \label{lem:df alpha}
    The induced map $df_\alpha : \spinc(Y) \to \spinc(Y)$ agrees with $\alpha_*$ with respect to the identification \eqref{eq:spinc identification}. That is, the following diagram commutes:
    \[
\begin{tikzcd}
    \dfrac{m+2\Z^s}{2M\Z^s} \ar[d,"\alpha_*"] \ar[r, "\cong"] & \spinc(Y(\Gamma)) \ar[d,"df_\alpha"] \\
    \dfrac{m+2\Z^s}{2M\Z^s} \ar[r,"\cong"] & \spinc(Y(\Gamma))
\end{tikzcd}
\]
\end{lemma}

\begin{proof}
    Naturality of the Chern class $c$ yields the commutative square on the left of \eqref{eq:commutative squares}.
\begin{equation}
\label{eq:commutative squares}
\begin{tikzcd}
    \spinc(E(\Gamma)) \ar[d,"c"] \ar[r,"df_\alpha"] & \spinc(E(\Gamma)) \ar[d,"c"] \\
    H_1(E(\Gamma),\Z) \ar[r, "(f_\alpha)_*"] & H_1(E(\Gamma),\Z)
\end{tikzcd}
\hskip4em
\begin{tikzcd}
    \spinc(E(\Gamma)) \ar[d,two heads] \ar[r,"df_\alpha"] & \spinc(E(\Gamma)) \ar[d,two heads] \\
    \spinc(Y(\Gamma)) \ar[r, "df_\alpha"] & \spinc(Y(\Gamma))
\end{tikzcd}
\end{equation}
With respect to the identification $H_1(E(\Gamma),\Z) \cong \Z^s$, the map $(f_\alpha)_*$ is just given by permuting coordinates according to $\alpha$. Gluing of $\spinc$-structures (see \cite[VI. 2]{Turaev}) gives the commutative square, with surjective vertical maps, on the right of \eqref{eq:commutative squares}. 
\end{proof}

The following result of Taylor, building on work of Deloup and Massuyeau \cite{DM}, will be useful in our analysis of the action of diffeomorphisms on $\spinc$ structures.

\begin{lemma}[{\cite[Remark 3.3]{Taylor}}] \label{lem:Taylor}
    Suppose  $Y_1$ and $Y_2$ are closed oriented $3$-manifolds and $f, g: Y_1\to Y_2$ are orientation-preserving diffeomorphisms. If the induced maps $f_*, g_* : H_1(Y_1;\Z) \to H_1(Y_2;\Z)$ are equal then $df, dg : \spinc(Y_1) \to \spinc(Y_2)$ are equal.
\end{lemma}

\begin{lemma}
    \label{lem:diffeo acting by conjugation}
    For any negative definite plumbing tree $\Gamma$, there is a diffeomorphism $\rho:Y(\Gamma) \to Y(\Gamma)$ such that $d\rho(\mf{s}) = \b{\mf{s}}$ for all $\mf{s}\in \spinc(Y(\Gamma))$ and $\rho_*(x) = -x$ for all $x\in H_1(Y(\Gamma),\Z)$.
\end{lemma}

\begin{proof}
    Recall the $4$-manifold $X=X(\Gamma)$.
    By \cite[Section 4.1.1]{BH}, there exists an orientation-preserving involution $\til{\rho}$ of $X$ whose induced map $H^2(X,\Z) \to H^2(X,\Z)$ is given by $x\mapsto -x$ for all $x\in H^2(X,\Z)$. Since $H^2(X,\Z)$ is free, $\spinc$ structures on $X$ can be identified with their first Chern class. Naturality of the first Chern class implies that the map $\spinc(X) \to \spinc(X)$ induced by $\til{\rho}$ is conjugation. Let $\rho$ be the restriction of $\til{\rho}$ to $\partial X = Y(\Gamma) = Y$. The restriction maps $H^2(X,\Z) \to H^2(Y, \Z)$ and $\spinc(X) \to \spinc(Y)$ are surjective, so $\rho^* : H^2(Y,\Z) \to H^2(Y,\Z)$ is multiplication by $-1$ and $d\rho$ is conjugation. The statement regarding $H_1(Y,\Z)$ follows from Poincar{\'e} duality.
\end{proof}

\subsection{A strategy for invariance}
\label{sec:a strategy for invariance}

 Suppose we have an object $I(\Gamma, [x])$ in some category for each pair of negative definite plumbing tree $\Gamma$ and $[x]\in \spinc(\Gamma) = \frac{m+2\Z^s}{2M\Z^s}$. Suppose further that $I(\Gamma,[x])$ is a diffeomorphism invariant, meaning that 
\begin{equation*}
    \label{eq:plumbing invariance}
    I(\Gamma, [x]) \cong I(\Gamma', [x']) \tag{D} 
\end{equation*}
whenever there is a diffeomorphism $f: Y(\Gamma) \to Y(\Gamma')$ with $df([x]) = [x']$. Here, we view $df$ as the map $\spinc(\Gamma) \to \spinc(\Gamma')$ which fits into the following diagram as the dashed arrow
\[
\begin{tikzcd}
\spinc(Y(\Gamma)) \ar[r, " df"] \ar[d,"\cong"] & \spinc(Y(\Gamma')) \ar[d,"\cong"] \\
\spinc(\Gamma) \ar[r, dashed] & \spinc(\Gamma').
\end{tikzcd}
\]
Then we may define an invariant (in the sense described in the introduction) of negative definite plumbed $3$-manifolds equipped with a $\spinc$ structure as follows. 
Let $Y$ be an oriented $3$-manifold and fix a diffeomorphism $g: Y\to Y(\Gamma)$ for some negative definite $\Gamma$. Define 
\[
I(Y, \mf{s}) := I(\Gamma, [x]),
\]
where $[x]$ is the image of $\mf{s}\in \spinc(Y)$ under the composition $\spinc(Y) \xrightarrow{dg} \spinc(Y(\Gamma)) \xrightarrow{\cong} \spinc(\Gamma)$, which we also denote by $dg$. 

\begin{lemma}
\label{lem:plumbing invaraince implies diffeo invariance}
If $I$ satisfies \eqref{eq:plumbing invariance} then the above assignment $I(Y, \mf{s})$ is an invariant.
\end{lemma}

\begin{proof}
    Suppose $Y'$ is another plumbed manifold with fixed diffeomorphism $g' : Y'\to Y(\Gamma')$, $f:Y\to Y'$ is a diffeomorphism with $\mf{s}':= df(\mf{s})$, and $[x']:= dg'(\mf{s}')$. Then $d(g'fg^{-1}) : \spinc(\Gamma) \to \spinc(\Gamma')$ sends $[x] \mapsto [x']$, so 
\[
I(Y, \mf{s}) = I(\Gamma, [x]) \cong I(\Gamma', [x']) = I(Y', \mf{s}'),
\]
where the middle isomorphism follows from \eqref{eq:plumbing invariance}.
\end{proof}

Consider the following two properties (invariance under Neumann moves and self-diffeomorphisms). First, if $\Gamma'$ is obtained from $\Gamma$ by a Neumann move with corresponding diffeomorphism $\eta : Y(\Gamma) \to Y(\Gamma')$, then 
\begin{equation*}
\label{eq:Neumann invariance}
    I(\Gamma, [x]) \cong I(\Gamma', d\eta([x])). \tag{N}
\end{equation*} 
Second, if $h:Y(\Gamma')\to Y(\Gamma')$ is a self-diffeomorphism, then 
\begin{equation*}
\label{eq:self-diffeo invariance}
    I(\Gamma', [x']) \cong I(\Gamma', dh([x'])). \tag{SD}
\end{equation*}

The following gives sufficient conditions for $I$ to satisfy \eqref{eq:plumbing invariance}. 

\begin{lemma}
\label{lem:suffices to check N and SD}
    If $I$ satisfies \eqref{eq:Neumann invariance} and \eqref{eq:self-diffeo invariance} then it satisfies \eqref{eq:plumbing invariance}. Moreover, if $I$ satisfies \eqref{eq:self-diffeo invariance} for minimal plumbings as well as \eqref{eq:Neumann invariance}, then it satisfies \eqref{eq:self-diffeo invariance} for all negative definite plumbings. 
\end{lemma}

\begin{proof}
    For the first statement, let $f:Y(\Gamma) \to Y(\Gamma')$ be a diffeomorphism. Then $\Gamma'$ can be related to $\Gamma$ via a sequence of Neumann moves, and we denote their composite diffeomorphism by $\eta: Y(\Gamma)\to Y(\Gamma')$. For $[x]\in \spinc(\Gamma)$, set $[x'] = df([x])$ and $[x''] = d\eta ([x])$. Then 
\[
I(\Gamma,[x]) \cong I(\Gamma', [x''] ) \cong I(\Gamma', [x'])
\]
where the first isomorphism follows from \eqref{eq:Neumann invariance} and the second follows from \eqref{eq:self-diffeo invariance} applied to $f \eta^{-1}$. 

For the second statement, suppose $\Gamma'$ is a (not necessarily minimal) negative definite plumbing tree, $[x']\in \spinc(\Gamma')$, and $f:Y(\Gamma') \to Y(\Gamma')$ is a diffeomorphism with $df([x']) = [x'']$. There is a  minimal plumbing tree $\Gamma$ and a sequence of Neumann moves relating $\Gamma$ to $\Gamma'$ (the only exception is if $Y(\Gamma')\cong S^3$, for which the statement is evident). Denote the associated diffeomorphism  by $\eta : Y(\Gamma) \to Y(\Gamma')$. Let $[x], [x''']\in \spinc(\Gamma)$ satisfy $d\eta([x]) = [x'], d\eta([x''']) = [x'']$. Then
\[
I(\Gamma', [x']) \cong I(\Gamma, [x]) \cong I(\Gamma, [x''']) \cong I(\Gamma', [x'']),
\]
where the first and third equivalences follow from \eqref{eq:Neumann invariance} and the middle one follows from self-diffeomorphism invariance for minimal plumbings applied to $\eta^{-1} f \eta$. 
\end{proof}

\begin{proof}[Proof of Corollary \ref{cor:Zhathat is invariant}]
       This follows from Lemma \ref{lem:suffices to check N and SD} and Theorem \ref{thm:main theorem} since $\Zhat$ satisfies \eqref{eq:Neumann invariance}, invariance under graph symmetries, and invariance under $\spinc$ conjugation.
\end{proof}

\section{The JSJ decomposition of plumbed manifolds}

Assume that $\Gamma$ is negative definite and minimal. Following \cite[3.6.6]{Nemethi_normal_surface}, the JSJ decomposition of $Y=Y(\Gamma)$ can be defined as follows. If $\Gamma$ has at most one high valency vertex then the set of JSJ tori $\tori=\tori(\Gamma)$ is empty (this occurs if and only if $Y$ is Seifert fibered). Suppose that $\Gamma$ has at least two high valency vertices. Pick one edge in each bridge of $\Gamma$ and denote this collection of edges by $b(\Gamma)$. Then the JSJ tori $\tori$ are those determined by the edges in $b(\Gamma)$. 

The case where $\Gamma$ has exactly one high valency vertex is dealt with in Section \ref{sec:one high valency vertex} and the case where $\Gamma$ has no high valency vertices (so $Y$ is a lens space) is dealt with in Section \ref{sec:lens spaces}.  The most involved case is where $\Gamma$ has at least two high-valency vertices, considered in Section \ref{sec: high valence}.

\begin{definition}
    \label{def:Ycut and Seifert pieces}
    Cutting $Y$ along $\tori$ results in the manifold $Y_{cut}$, a disjoint union of Seifert manifolds. We call each component of $Y_{cut}$ a \emph{plumbed-Seifert piece} of $Y$.
\end{definition} 

If $\Gamma$ has at least two high-valency vertices then the plumbed-Seifert pieces of $Y$ are naturally in bijection with the high valency vertices of $\Gamma$. In this case, each plumbed-Seifert piece $Z$ has nonempty boundary consisting of tori and may be represented by a type of plumbing tree $\Gamma_Z$ which we call a \emph{fat vertex}, shown in \eqref{eq: fat vertex}.

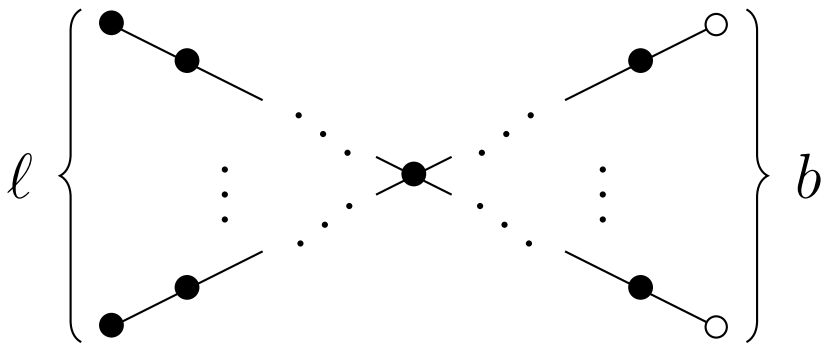
\begin{equation}
\label{eq: fat vertex}
    \begin{aligned}
         \begin{tikzpicture}
 \node at (0,0) {$\bullet$};

 \node at (-2,1) {$\bullet$};

\node at (-1.5,.75) {$\bullet$};

\draw (-2,1) -- (-1,.5);

\draw (0,0) -- (-.25,.125);

\node at (-.6,.4) {$\ddots$};

 \node at (-2,-1) {$\bullet$};
\node at (-1.5,-.75) {$\bullet$};

\draw (-2,-1) -- (-1,-.5);
\draw (0,0) -- (-.25,-.125);
\node at (-.6,-.2) {$\iddots$};

\node at (-1.25,0 ){$\vdots$};

\draw[decorate, decoration={brace, mirror,amplitude=4pt}] (-2.2,1.1) -- (-2.2,-1.1)
        node[midway, left=5pt] {$\ell$};

        \draw[decorate, decoration={brace,amplitude=4pt}] (2.2,1.1) -- (2.2,-1.1)
        node[midway, right=5pt] {$b$};

%%%%%%%%%%%%%%%%%%%%%%%%%%%%%
\begin{scope}[xscale= -1]

\node at (-1.5,.75) {$\bullet$};

\draw (-2,1) -- (-1,.5);

\draw (0,0) -- (-.25,.125);

\node at (-.6,.4) {$\iddots$};

\node at (-1.5,-.75) {$\bullet$};

\draw (-2,-1) -- (-1,-.5);
\draw (0,0) -- (-.25,-.125);
\node at (-.6,-.2) {$\ddots$};

    \filldraw[fill=white, draw=black] (-2,1) circle (2pt);

\filldraw[fill=white, draw=black] (-2,-1) circle (2pt);

\node at (-1.25,0 ){$\vdots$};
\end{scope}

    \end{tikzpicture}
    \end{aligned}
\end{equation}
Here, $\ell\geq 0, b \geq 1$, and $\ell+b \geq 3$ is the degree of the high valency vertex corresponding to $Z$. The solid vertices $\bullet$ are weighted according to $\Gamma$ and the hollow vertices $\circ$ are unweighted.  Hollow vertices arise from cutting $\Gamma$ along the chosen edges $e\in b(\Gamma)$ as shown in \eqref{eq:cutting edge} and correspond to boundary components of $Z$. 
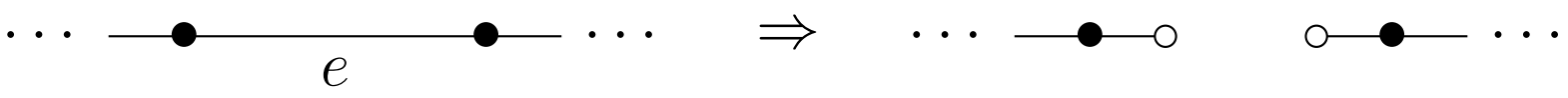
\begin{equation}
\label{eq:cutting edge}
    \begin{aligned}
\begin{tikzpicture}
    \draw (0,0) -- (3,0);
    \node at (.5,0) {$\bullet$};
    \node at (2.5,0) {$\bullet$};
    \node[left] at (0,0) {$\cdots$};
    \node[right] at (3,0) {$\cdots$};
    \node[below] at (1.5,0) {$e$};

    %%%%%%%%%%%%%%%
\node at (4.5,0) {$\Rightarrow$};

    \begin{scope}[shift={(6,0)}]
            \draw (0,0) -- (1,0);
            \draw (2,0) -- (3,0);
    \node at (.5,0) {$\bullet$};
    \node at (2.5,0) {$\bullet$};
    \node[left] at (0,0) {$\cdots$};
    \node[right] at (3,0) {$\cdots$};

       \filldraw[fill=white, draw=black] (1,0) circle (2pt);
    \filldraw[fill=white, draw=black] (2,0) circle (2pt);

    \end{scope}
\end{tikzpicture}
    \end{aligned}
\end{equation}

The fat vertex $\Gamma_Z$ encodes the Seifert fibered structure of $Z$.  The base surface of $Z$ is a $2$-sphere with $b$ open disks removed and $\ell$ exceptional points. The legs ending at solid vertices correspond to exceptional fibers.
The framings along degree-$2$ vertices on a leg that ends at a hollow vertex give a parameterization of the corresponding boundary torus; they do not contribute to the topology of $Z$. 
We can obtain $Y$ from $Y_{cut}$ by gluing via $J=\begin{psmallmatrix} 0 & 1 \\ 1 & 0 \end{psmallmatrix}$ maps.

\begin{proposition}
\label{prop:diffeomorphism is fiber preserving}
Let $\Gamma$ be a minimal negative definite plumbing tree with at least one high-valency vertex. 
    If $Z_1, Z_2 \subset Y_{cut}$ are plumbed-Seifert pieces, then any orientation-preserving diffeomorphism $f:Z_1\to Z_2$ is isotopic to a fiber-preserving one. 
\end{proposition}

\begin{proof}
Suppose first that $\partial Z_1\neq \varnothing$. By \cite[Corollary 3.12]{JWW}, the Seifert fibration of $Z_1$ is unique up to isotopy unless $Z_1$ is the twisted $I$-bundle over the Klein bottle. In this case, the discussion immediately following \cite[Theorem 3.1]{JWW} gives the desired statement.
In the closed case, see \cite[Theorems 3.1, 3.2 and Lemmas 3.5, 3.6]{JWW}.
\end{proof}

\section{Exactly one high valency vertex}
\label{sec:one high valency vertex}
The goal of this section is to prove Theorem \ref{thm:main theorem} in the special case of negative definite plumbing trees $\Gamma$ with a single vertex $v_0$ of degree $r\geq 3$. We assume $\Gamma$ is minimal, in the sense that there are no $(-1)$ framed vertices of degree $1$ or $2$. We continue denoting $X:=X(\Gamma)$, $Y:=Y(\Gamma)=\partial X$. The plumbing structure gives rise to a Seifert fibration on $Y$, starting from the circle product structure over the punctured sphere at the center vertex, and extending it to a Seifert fibration over the legs of the star graph.

\begin{proof}[Proof of Theorem \ref{thm:main theorem} for a single high degree vertex]
Recalling Proposition \ref{prop:diffeomorphism is fiber preserving}, let $g\colon Y\to Y$ be a fiber-preserving homeomorphism that is homotopic to the homeomorphism $f$ in the statement of the theorem. Since it is fiber-preserving, $g$ induces a self-homeomorphism of the base orbifold, the $2$-sphere with $r$ cone points. Since the base of the fibration is orientable, there is a coherent orientation of the fibers.

We refer the reader to \cite{NR} for background on the Seifert invariants associated with singular fibers; we choose normalized pairs $(\alpha, \beta)$ with $0<\beta<\alpha$. The homeomorphism of the base orbifold permutes the cone points, preserving the Seifert invariants, cf. \cite[Theorem 1.1]{NR}. If a leg of the star graph has weights $-b_1,\ldots,-b_\ell$, then according to \cite[Corollary 5.7]{Neumann_calculus}, the Seifert pair satisfies  
\[\alpha/(\alpha-\beta)=[b_1,\ldots,b_\ell].\]
Since $b_j\ge 2$, uniqueness of the continued-fraction expansion in Lemma \ref{lem:continued fractions} implies that corresponding legs have equal weights. 

To analyze the induced map on the $\spinc$ structures, first we consider the induced map on homology. The first homology $H_1(Y;\Z)$ is generated by the classes represented by the generic fiber $h$ and the singular fibers $c_1, \ldots, c_r$. Considering the surgery presentation corresponding to the star plumbing graph, these classes are represented by meridians respectively to the central component and to the ending component in each leg. 
Since $f$ is homotopic to $g$ and $g$ is fiber-preserving, 
\[ f_*(h)=g_*(h)=\varepsilon h, \qquad  f_*(c_i)=g_*(c_i)=\varepsilon c_{\sigma(i)}\] 
where $\sigma$ is the permutation of the singular fibers induced by $g$, and $\varepsilon\in\{ \pm 1\}$.

Denoting by $\alpha$ the automorphism of the star graph $\Gamma$ induced by the permutation $\sigma$ and recalling the corresponding self-diffeomorphism $f_{\alpha}$ of $Y$ from Lemma \ref{lem:f_alpha}, we have
\[ f_*=\varepsilon (f_{\alpha})_* \;\;\,  {\rm on} \;\, H_1(Y;\mathbb{Z}). \]
By Lemma \ref{lem:Taylor}, two orientation-preserving diffeomorphisms of a $3$-manifold inducing the same map on $H_1(\, . \, ;\mathbb{Z})$ also induce the same map of $\spinc$ structures. If $\varepsilon=1$, this gives $df= df_{\alpha}=\alpha_*$, compare Lemma \ref{lem:df alpha}.

If $\varepsilon=-1$, consider the diffeomorphism $\rho$ from Lemma \ref{lem:diffeo acting by conjugation}. Since $\spinc$ structures are a torsor over $H^2(Y; {\mathbb Z})$ and $\rho$ acts on $\spinc$ structures by conjugation, it acts by minus the identity on $H^2 (Y; {\mathbb Z})$ and by Poincar\'{e} duality also on $H_1(Y; {\mathbb Z})$. It follows that $f_*=(\rho\circ f_{\alpha})_*$, and
Taylor's result gives \[ df(\mf{s})=d\rho(df_{\alpha}(\mf{s}))=\overline{\alpha_*(\mf{s})}.\]
It follows that in the case of a star-shaped plumbing graph, the action of any orientation-preserving diffeomorphism on $\spinc$ structures is induced by a graph automorphism, possibly composed with $\spinc$ conjugation. 
\end{proof}

\section{At least two high valency vertices}\label{sec: high valence}

We continue to assume that $\Gamma$ is a minimal, negative definite plumbing tree with associated $3$-manifold $Y=Y(\Gamma)$ and at least two high valency vertices. 

 Fix an orientation-preserving diffeomorphism $f: Y\to Y$. We may assume that $f(\tori) = \tori$. Then there  is an induced diffeomorphism $f_{cut} : Y_{cut} \to Y_{cut}$ which permutes the plumbed-Seifert pieces. Suppose that $f_{cut}$ takes a plumbed-Seifert piece $Z_1$ to a plumbed-Seifert piece $Z_2$. Let $T_1 \subset \partial Z_1$ be a boundary torus which gets sent via $f_{cut}$ to the boundary torus $T_2 \subset \partial Z_2$. To reconstruct $\Gamma$, we glue $T_1$ to some boundary torus $T_3$ in some other plumbed-Seifert piece $Z_3$, and similarly glue $T_2$ to $T_4\subset \partial Z_4$. See \eqref{eq:gluing schematic} for a schematic, where we write $\Gamma_i = \Gamma_{Z_i}$ for the corresponding fat vertices.
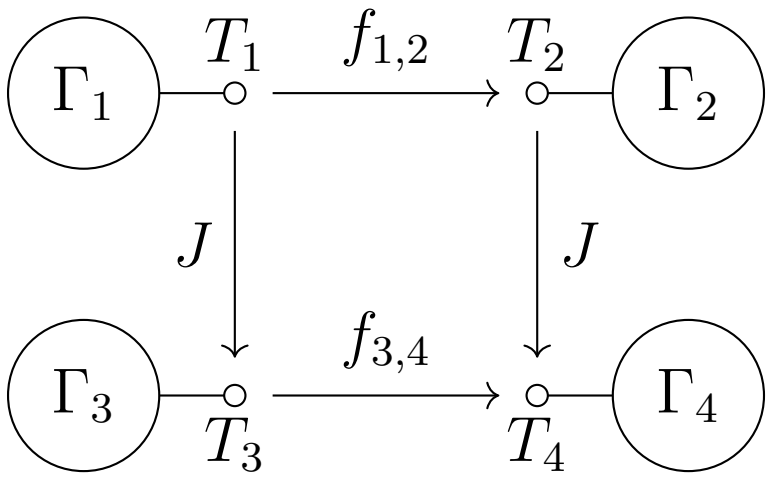
\begin{equation}
    \label{eq:gluing schematic}
    \begin{aligned}
     \begin{tikzpicture}

 \node at (0,0) {$\Gamma_1$};
 \draw (0,0) circle [radius=.5];
\draw (.5,0) -- (1,0);
 \filldraw[fill=white, draw=black] (1,0) circle (2pt);

 \node at (4,0) {$\Gamma_2$};
 \draw (4,0) circle [radius=.5];
\draw (3.5,0) -- (3,0);
 \filldraw[fill=white, draw=black] (3,0) circle (2pt);

 \node at (0,-2) {$\Gamma_3$};
  \draw (0,-2) circle [radius=.5];
\draw (.5,-2) -- (1,-2);
 \filldraw[fill=white, draw=black] (1,-2) circle (2pt);

 \node at (4,-2) {$\Gamma_4$};
 \draw (4,-2) circle [radius=.5];
\draw (3.5,-2) -- (3,-2);
 \filldraw[fill=white, draw=black] (3,-2) circle (2pt);

\draw[->] (1.25,0) -- (2.75,0) node [midway, above] {$f_{1,2}$}; 
\draw[->] (1.25,-2) -- (2.75,-2) node [midway, above] {$f_{3,4}$}; 

\draw[->] (1,-.25) -- (1,-1.75) node [midway, left] {$J$}; 
\draw[->] (3,-.25) -- (3,-1.75) node [midway, right] {$J$}; 

\node[above] at (1,0) {$T_1$};
\node[above] at (3,0) {$T_2$};

\node[below] at (1,-2) {$T_3$};
\node[below] at (3,-2) {$T_4$};
    \end{tikzpicture}
    \end{aligned}
\end{equation}
The notation allows for repetition: for instance, it may be that $Z_1 = Z_2$, so that both $T_1$ and $T_2$ are boundary tori in the same plumbed-Seifert piece. For $(i,j) \in \{(1,2), (3,4) \}$, let $f_{i,j} : T_i \to T_j$ denote the restriction of $f_{cut}$ to $T_i$. 

Write the relevant fat vertices as  in \eqref{eq:fat vertex J gluing}
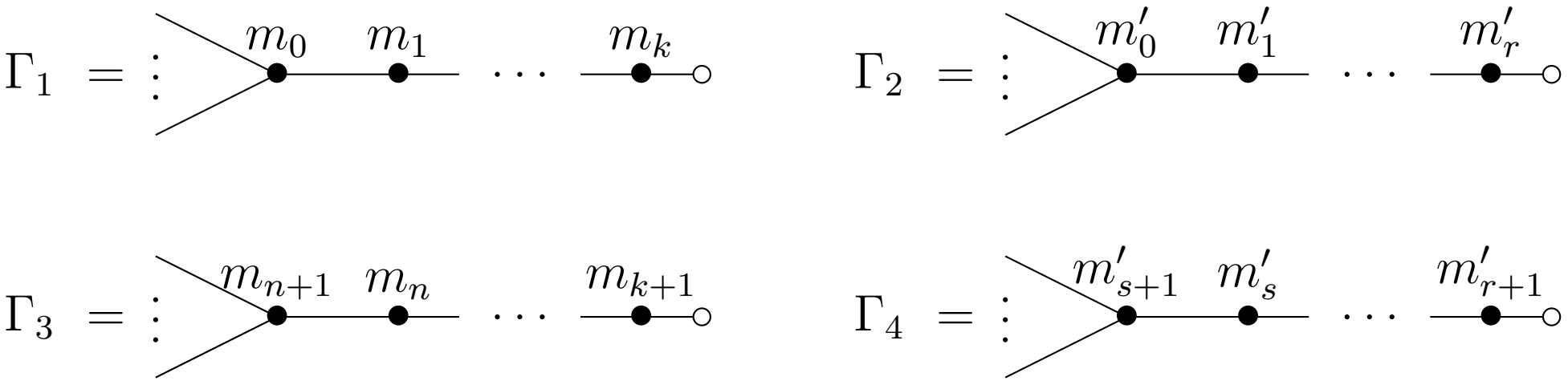
\begin{equation}
\label{eq:fat vertex J gluing}
\begin{aligned}
 \begin{tikzpicture}
 \node at (0,0) {$\bullet$};

\draw (0,0) -- (-1,.5);

\draw (0,0) -- (-1,-.5);

\node at (-1,.1 ){$\vdots$};

\draw (0,0) -- (1.5,0);

\node at (1,0) {$\bullet$};

\node at (2,0) {$\ldots$};

\draw (2.5,0) -- (3.5,0);

\node at (3,0) {$\bullet$};

\filldraw[fill=white, draw=black] (3.5,0) circle (2pt);

\node[above] at (0,0) {$m_0$};
\node[above] at (1,0) {$m_1$};
\node[above] at (3,0) {$m_k$};

\node at (-1.75,0) {$\Gamma_1 \ = $};

%%%%%%%%%%%%%%%%%%%%%%%%%%%%%
%%%%%%%%%%%%%%%%%%%%%%%%%%%%%
\begin{scope}[shift={(7,0)}]
     \node at (0,0) {$\bullet$};

\draw (0,0) -- (-1,.5);

\draw (0,0) -- (-1,-.5);

\node at (-1,.1){$\vdots$};

\draw (0,0) -- (1.5,0);

\node at (1,0) {$\bullet$};

\node at (2,0) {$\ldots$};

\draw (2.5,0) -- (3.5,0);

\node at (3,0) {$\bullet$};

\filldraw[fill=white, draw=black] (3.5,0) circle (2pt);

\node[above] at (0,0) {$m_{0}'$};
\node[above] at (1,0) {$m_1'$};
\node[above] at (3,0) {$m_{r}'$};

\node at (-1.75,0)  {$\Gamma_2\ =$};
\end{scope}

%%%%%%%%%%%%%%%%%%%%%%%%%%%%%
%%%%%%%%%%%%%%%%%%%%%%%%%%%%%
%%%%%%%%%%%%%%%%%%%%%%%%%%%%%
%%%%%%%%%%%%%%%%%%%%%%%%%%%%%
\begin{scope}[shift={(0,-2)}]
 \node at (0,0) {$\bullet$};

\draw (0,0) -- (-1,.5);

\draw (0,0) -- (-1,-.5);

\node at (-1,.1 ){$\vdots$};

\draw (0,0) -- (1.5,0);

\node at (1,0) {$\bullet$};

\node at (2,0) {$\ldots$};

\draw (2.5,0) -- (3.5,0);

\node at (3,0) {$\bullet$};

\filldraw[fill=white, draw=black] (3.5,0) circle (2pt);

\node[above] at (0,0) {$m_{n+1}$};
\node[above] at (1,0) {$m_n$};
\node[above] at (3,0) {$m_{k+1}$};

\node at (-1.75,0)  {$\Gamma_3\ =$};

%%%%%%%%%%%%%%%%%%%%%%%%%%%%%
%%%%%%%%%%%%%%%%%%%%%%%%%%%%%
\begin{scope}[shift={(7,0)}]
     \node at (0,0) {$\bullet$};

\draw (0,0) -- (-1,.5);

\draw (0,0) -- (-1,-.5);

\node at (-1,.1){$\vdots$};

\draw (0,0) -- (1.5,0);

\node at (1,0) {$\bullet$};

\node at (2,0) {$\ldots$};

\draw (2.5,0) -- (3.5,0);

\node at (3,0) {$\bullet$};

\filldraw[fill=white, draw=black] (3.5,0) circle (2pt);

\node[above] at (0,0) {$m_{s+1}'$};
\node[above] at (1,0) {$m_s'$};
\node[above] at (3,0) {$m_{r+1}'$};

\node at (-1.75,0)  {$\Gamma_4\ =  $};
\end{scope}

\end{scope}
    \end{tikzpicture}
\end{aligned}
\end{equation}
The vertices labeled $m_0, \ldots, m_k, m_{k+1}, \ldots, m_{n+1}$ and those labeled $m_0', \ldots, m_r', m_{r+1}', \ldots, m_{s+1}'$ correspond to bridges in $\Gamma$.

\begin{lemma} 
\label{lem:bridges are equal}
Using the notation established above, the following hold.
\begin{enumerate}
    \item With respect to the parameterization of all the relevant boundary tori, we have that $(f_{1,2})_* : H_1(T_1,\Z) \to H_1(T_2,\Z)$ is $\varepsilon I$ for some $\varepsilon\in \{\pm 1\}$. \label{item:map is pm id}
    \item The above sign depends only on $f$ and is the same for every pair of boundary tori $T_i, T_j$ with $f_{cut}(T_i) = T_j$. \label{item:signs are the same}
    \item We have $s=n$ and $m_i = m_i'$ for all $1\leq i \leq n$. \label{item: weights are equal along bridges}
\end{enumerate}

\end{lemma}

\begin{proof}

We have a commutative diagram

\begin{equation}
\label{eq:fat vertex gluing commutative diagram}
\begin{tikzcd}
H_1(T,\Z) \ar[r, "A_1"] \ar[d, "(f_{1,2}^\times)_*"']
& H_1(T_1,\Z) \ar[r, "J"] \ar[d, "(f_{1,2})_*"']
& H_1(T_3,\Z) \ar[d, "(f_{3,4})_*"]
& H_1(T,\Z) \ar[l, "A_3"'] \ar[d, "(f_{3,4}^\times)_*"] \\
H_1(T,\Z) \ar[r, "A_2"']
& H_1(T_2,\Z) \ar[r, "J"']
& H_1(T_4,\Z)
& H_1(T,\Z) \ar[l, "A_4"]
\end{tikzcd}.
\end{equation}
Here, $T = S^1 \times S^1$ is the standard torus and $H_1(T,\Z) \cong \Z^2$ via the standard basis $(\mu, \lambda)$, and $A_i$ is induced by the diffeomorphism realizing the parameterization of $T_i$, which can be read off from $\Gamma_i$; see the discussion preceding \cite[Lemma 5.3]{Neumann_calculus}. Explicitly,
\[
A_1 = H_{m_k} J \cdots J H_{m_2} J H_{m_1}J,
\]
where $H_a$ is as in \eqref{eq:vertex matrix}, and the other $A_i$ are similar. We claim that $(f_{1,2}^\times)_*$  and $(f_{3,4}^\times)_*$ are given in coordinates by 
\[
(f_{1,2}^\times)_* = \begin{pmatrix}
    \varepsilon & 0 \\
    a & \varepsilon
\end{pmatrix} 
\ \text{ and } \ 
(f_{3,4}^\times)_* = \begin{pmatrix}
    \delta & 0 \\
    b & \delta
\end{pmatrix}
\]
for some $\varepsilon, \delta \in \{\pm 1\}$, $a,b\in \Z$. To see this, first note that Proposition \ref{prop:diffeomorphism is fiber preserving} implies that $f_{1,2}^\times$ sends the fiber $\lambda$ to $\varepsilon  \lambda$ for some $\varepsilon = \pm 1$. Therefore $(f_{1,2}^\times)_*$ is lower triangular, its bottom right entry is $\varepsilon$, and its top left entry must also be $\varepsilon$ since $f_{1,2}$ is orientation-preserving. The argument for $f_{3,4}^\times$ is the same. Item \eqref{item:map is pm id} is the statement that $a=b=0$, which we will now show.

The commutative diagram \eqref{eq:fat vertex gluing commutative diagram} gives $
A_4^{-1} J A_2 f_{1,2}^\times = f_{3,4}^\times A_3^{-1} J A_1$. 
By \eqref{eq:bridge or leg matrix},
\[
A_4^{-1}JA_2 =
\begin{pmatrix}
    Q_s' & P_s' \\
    -Q_{s-1}' & -P_{s-1}'
\end{pmatrix},
\qquad
A_3^{-1}JA_1 =
\begin{pmatrix}
    Q_n & P_n \\
    -Q_{n-1} & -P_{n-1}
\end{pmatrix},
\]
which implies
\[
\begin{pmatrix}
    \varepsilon Q_s' + aP_s' & \varepsilon P_s' \\
    -\varepsilon Q_{s-1}' - aP_{s-1}' &
    -\varepsilon P_{s-1}'
\end{pmatrix}
=
\begin{pmatrix}
    \delta Q_n & \delta P_n \\
    bQ_n-\delta Q_{n-1} & bP_n-\delta P_{n-1}
\end{pmatrix}.
\]
We have
$\varepsilon P_s'=\delta P_n$, and since $P_n, P_s'>0$ by \cite[Lemma 5.2]{Neumann_calculus}, it follows that
$\varepsilon=\delta$ and $P_n=P_s'$.
Set $P:=P_n=P_s'$.
We have
\[
a=\frac{\varepsilon(Q_n-Q_s')}{P},
\qquad
b=\frac{\varepsilon(P_{n-1}-P_{s-1}')}{P}.
\]

All
$-m_i,-m_j' \geq 2$ by minimality, so item \eqref{item:continued fraction >1} of Lemma \ref{lem:continued fractions}  implies
\[
0\leq Q_n<P_n, \qquad 0\leq P_{n-1}<P_n, \qquad 0\leq Q_s'<P_s', \qquad 0\leq P_{s-1}'<P_s'.
\]
These inequalities also hold for an empty bridge, using
$P_0=1$ and $Q_0=P_{-1}=0$.
Then $
|Q_n-Q_s'|<P$ and $
|P_{n-1}-P_{s-1}'|<P$,
showing $a=b=0$ and proving
item \eqref{item:map is pm id}.

For item \eqref{item:signs are the same}, note that $\varepsilon=1$ and $\varepsilon=-1$ correspond to $f_{1,2}^{\times}$ preserving and reversing the fiber orientation, respectively. Connectedness of $\Gamma$ ensures that the sign is consistent. Finally, $a=0$ above implies that  $Q_n = Q_s'$. If $Q_n=0$ then $n=s=0$ and item \eqref{item: weights are equal along bridges} holds trivially. Otherwise, $P_n/Q_n = P_s'/Q_s'$, which yields item \eqref{item: weights are equal along bridges} by Equation \eqref{eq:ratio is continued fraction} and item \eqref{item:continued fractions uniqueness} of Lemma \ref{lem:continued fractions}. 
\end{proof}

\begin{lemma}
    \label{lem:central framings are equal}
Suppose $f_{cut}$ takes a plumbed-Seifert piece $Z_1$ to a plumbed-Seifert piece $Z_2$.   
\begin{enumerate}
    \item The framings of the high-valency vertices in the corresponding fat vertices are equal. \label{item:central framings are equal}
    \item If $g : Z_1\to Z_2$ is a fiber-preserving diffeomorphism isotopic to $f_{cut} :Z_1\to Z_2$ and $g$ sends a singular fiber $H\subset Z_1$ to the singular fiber $H'\subset Z_2$, then the leg corresponding to $H$ in $\Gamma_{Z_1}$ has equal length to the leg corresponding to $H'$ in $\Gamma_{Z_2}$, and the framings on these legs agree when read from the high-valency vertex to the leaf.  \label{item:leg framings are equal}
\end{enumerate}

\end{lemma}

\begin{proof}
Let $v$ and $v'$ denote the high-valency vertices
of $\Gamma_{Z_1}$ and $\Gamma_{Z_2}$, respectively, with framings $m_v$ and $m_{v'}$. By Proposition \ref{prop:diffeomorphism is fiber preserving}, the restriction of $f_{cut}$ to $Z_1$ is isotopic to a fiber-preserving diffeomorphism $g: Z_1\to Z_2$. Remove the interiors of sufficiently small disjoint fibered solid torus neighborhoods $N_1 \subset Z_1$ and $N_2 \subset Z_2$ of the singular fibers, corresponding to legs in $\Gamma_{Z_1}$ and $\Gamma_{Z_2}$, such that $g$ restricts to a diffeomorphism (with the same notation) $g:Z_1\setminus N_1 \to Z_2\setminus N_2$. Identify $Z_1\setminus N_1 \cong E(v)$ and $Z_2\setminus N_2 \cong E(v')$, where we use the notation at the beginning of Section \ref{sec:plumbed manifolds}. 
Write $\partial E(v) = T_1 \sqcup \cdots \sqcup T_d$ and $\partial E(v') = T_1' \sqcup \cdots \sqcup T_d'$ with $g(T_i) = T_i'$ for all $1\leq i \leq d$ and each of $T_1, T_1'$ corresponding to a bridge in $\Gamma$. Here $d$ is the degree of $v$, which equals the degree of $v'$.

Recall that $E(v) = B(d) \times S^1$ where $B(d)$ is a $2$-sphere with $d$ open disks removed. Write $\mu_1, \ldots, \mu_d$ for the $d$ oriented curves comprising $\partial (B(d) \times \{*\}) \subset E(v)$, with $\mu_1 + \cdots +\mu_d = 0$ in $H_1(E(v), \Z)$.  Fix a point $p_i$ in each $\mu_i$ and let $\lambda_i = \{p_i\} \times S^1 \subset T_i$.  Recall that each $T_i$, $1\leq i \leq d$, is parameterized via $(\beta_i, \lambda_i)$ where $\beta_i = \mu_i- n_i \lambda_i$ for some choice of $n_1, \ldots, n_d \in \Z$ satisfying $\sum_i n_i = m_v$. Denote by $\mu_1', \ldots, \mu_d', \lambda_1', \ldots, \lambda_d'$ the analogous curves in $E(v')$, with each $T_i'$ parameterized via $(\beta_i', \lambda_i')$ with $\beta_i' = \mu_i' - n_i' \lambda_i'$ subject to $\sum_i n_i'=m_{v'}$.

Let $g_i : H_1(T_i,\Z) \to 
H_1(T_i',\Z)$ denote the induced map.
Since $g$ is fiber-preserving,  $g_i = \begin{pmatrix}
    \varepsilon & 0 \\
    a_i & \varepsilon
\end{pmatrix} $ for some $a_i\in \Z$, and $\varepsilon\in \{\pm 1\}$ as in Lemma \ref{lem:bridges are equal} is the same for all $i$. We claim that each $a_i = 0$. If $T_i$ corresponds to a bridge then this follows from Lemma \ref{lem:bridges are equal}. 
Suppose that $T_i, T_i'$ correspond to legs, and let $(-b_1, \ldots, -b_k)$, $(-b_1', \ldots, -b_\ell')$ be their framings, each read from the high-valency vertex to the leaf.  Using \eqref{eq:bridge or leg matrix}, we see that the meridians of the solid tori glued to $T_i$ and $T_i'$ are given in coordinates by $\begin{pmatrix}
    P_k \\ -Q_k
\end{pmatrix}$ and  $\begin{pmatrix}
    P_\ell' \\ -Q_\ell'
\end{pmatrix}$ up to a sign. Indeed, the first curve is 
\[
\begin{pmatrix}
    Q_k & P_k  \\
    -Q_{k-1} & -P_{k-1} 
\end{pmatrix}^{-1} \begin{pmatrix}
    0 \\ 1
\end{pmatrix}
=
\begin{pmatrix}
    P_k \\ 
    -Q_k
\end{pmatrix}
\]
and similarly for the second. Since $g$ extends to these solid tori, we have 
\[
\begin{pmatrix}
    \varepsilon & 0 \\
    a_i & \varepsilon
\end{pmatrix}
\begin{pmatrix}
    P_k \\ 
    -Q_k
\end{pmatrix}
=
\begin{pmatrix}
    \varepsilon P_k \\
    a_i P_k - \varepsilon Q_k
\end{pmatrix}
=
\delta \begin{pmatrix}
    P_\ell' \\ 
    -Q_\ell'
\end{pmatrix}
\]
for some $\delta \in \{\pm 1\}$. It follows that $\varepsilon = \delta$ and $a_i = \frac{\varepsilon(Q_k - Q_\ell')}{P_k} = 0$ using arguments analogous to the proof of Lemma \ref{lem:bridges are equal}.

Next, consider the induced map $g_* : H_1(E(v), \Z) \to H_1(E(v'), \Z)$. Let $\lambda \subset E(v)$, $\lambda'\subset E(v')$ be fiber curves.  We have $\sum_{i=1}^d \beta_i = - m_v \lambda$ and $\sum_{i=1}^d \beta_i' = -m_{v'} \lambda'$ in $ H_1(E(v), \Z)$ and $ H_1(E(v'), \Z)$, respectively. Then 
\[
-\varepsilon m_v \lambda' =g_*(-m_v \lambda) = g_*(\sum_{i=1}^d \beta_i) = \varepsilon \sum_{i=1}^d \beta_i' = - \varepsilon m_{v'} \lambda',
\]
which implies $m_v = m_{v'}$ and proves item \eqref{item:central framings are equal}. 

Note that the above arguments imply $P_k/Q_k = P_\ell'/Q_\ell'$, so item \eqref{item:leg framings are equal} follows from minimality and Lemma \ref{lem:continued fractions}.

\end{proof}

\begin{definition}
    Let $f: Y\to Y$ be a diffeomorphism. For each plumbed-Seifert piece $Z$, fix a fiber-preserving diffeomorphism $g : Z\to f_{cut}(Z)$ isotopic to $f_{cut}: Z\to f_{cut}(Z)$, guaranteed by Proposition \ref{prop:diffeomorphism is fiber preserving}. For $v\in \V(\Gamma)$, we define $\alpha(v)$ depending on $\delta_v$, as follows.
    \begin{itemize}
        \item Suppose $\delta_v\geq 3$ and let $Z$ denote the plumbed-Seifert piece corresponding to $v$. Let $Z' = f_{cut}(Z)$ be its image under $f_{cut}$ with corresponding high valency vertex $v'$. Set $\alpha(v) = v'$. 
        \item Suppose $\delta_v = 1$ and let $u$ be the unique high valency vertex which is joined by a leg to $v$. Let $Z$ be the plumbed-Seifert piece corresponding to $u$, and let $Z' = f_{cut}(Z)$ be the plumbed-Seifert piece corresponding to $u' = \alpha(u)$. Denote by $H \subset Z$ the exceptional fiber corresponding to $v$ and by $H' = g(H) \subset Z'$ its image, corresponding to some leaf $v'$ of $\Gamma_{Z'}$. Set $\alpha(v) = v'$.
        \item Suppose $\delta_v = 2$ and that $v$ lies in a bridge $\u{b}$. Let $u_1, u_3$ be the two high-valency vertices connected by the bridge, with corresponding plumbed-Seifert pieces $Z_1, Z_3$ and fat vertices $\Gamma_1, \Gamma_3$. Let $Z_2 = f_{cut}(Z_1)$, $Z_4 = f_{cut}(Z_3)$. The bridge $\u{b}$ determines boundary tori $T_i\subset Z_i$ for $i=1,3$. Let $T_2 = f_{cut}(T_1)\subset Z_2$ and $T_4 = f_{cut}(T_3) \subset Z_4$. Necessarily, $T_2$ and $T_4$ correspond to the same bridge $\u{b}'$. Lemma \ref{lem:bridges are equal} implies that the bridges are equal, so there is a corresponding vertex $v'$ in $\u{b}'$, and we set $\alpha(v) = v'$.
        \item Suppose $\delta_v = 2$ and that $v$ lies in a leg. Let $u$ be the leaf endpoint of the leg, and $u' = \alpha(u)$ as defined above. The two legs determined by $u$ and $u'$ are equal by item \eqref{item:leg framings are equal} of Lemma \ref{lem:central framings are equal}. Then there is a corresponding vertex $v'$ in the leg determined by $u'$, and we set $\alpha(v) = v'$.
    \end{itemize}
\end{definition}

   \begin{lemma}
       The above $\alpha$ is a weighted graph automorphism.
   \end{lemma}

\begin{proof}
    This follows from Lemmas \ref{lem:bridges are equal} and \ref{lem:central framings are equal}.
\end{proof}

\begin{theorem}
    The induced map $df: \spinc(Y) \to \spinc(Y)$ is equal to $df_{\alpha}$ or to $\b{df_\alpha}$.
\end{theorem}
\begin{proof}
    We will show that $f_* = \varepsilon (f_\alpha)_*$ as maps $H_1(Y, \Z) \to H_1(Y, \Z)$, where $\varepsilon$ is the sign in Lemma \ref{lem:bridges are equal}. If $\varepsilon=1$, then $df = df_\alpha$ by  Lemma \ref{lem:Taylor}. If $\varepsilon=-1$, then consider the map $\rho$ from Lemma \ref{lem:diffeo acting by conjugation}. We have $f_*  = (\rho \circ f_\alpha)_*$, and another
application of Lemma \ref{lem:Taylor} gives
$df = d(\rho \circ f_\alpha) = \overline{df_\alpha}$.

For a vertex $v\in \V(\Gamma)$, let $\lambda_v \subset \operatorname{int}(E(v)) \subset Y(\Gamma)$ be an oriented circle fiber. In the Dehn surgery description of $Y(\Gamma)$ in Section \ref{sec:spinc structures}, $\lambda_v$ is given by the meridian $\mu_v$ of the component $L_v$, so Lemma \ref{lem:f_alpha} implies $(f_\alpha)_*(\lambda_v) = \lambda_{\alpha(v)}$. We will show that $f_*(\lambda_v) = \varepsilon \lambda_{\alpha(v)}$, which implies $f_* = \varepsilon(f_\alpha)_*$ since  $\{\lambda_v \mid v\in \V(\Gamma)\}$ generates $H_1(Y,\Z)$.

First, let $v$ be a high-valency vertex and consider its corresponding plumbed-Seifert piece $Z$, and set $Z'=f_{cut}(Z)$. Let $g$ denote the chosen fiber-preserving representative of the isotopy class of $f_{cut} : Z \to Z'$. Let $j : Z\to Y$ and $j': Z'\to Y$ denote the natural inclusions. By construction, $f\circ j = j' \circ (f_{cut}\vert_Z)$, and since $(f_{cut} \vert_Z)_* = g_*$ as maps $H_1(Z,\Z) \to H_1(Z', \Z)$, it follows that $f_*(\lambda_v) = \varepsilon \lambda_{\alpha(v)}$.

To complete the proof, we induct on the distance of a vertex lying in a bridge or leg from a high-valency vertex. To begin, suppose that $u$ is adjacent to $v$. Let $T \subset\partial E(v)$ and $T' \subset \partial E(\alpha(v))$ be the torus boundary components corresponding to the edge $v$---$u$ and $\alpha(v)$---$\alpha(u)$, respectively. Gluing along these edges yields $\beta_T = \lambda_u$ and $\beta_{T'} = \lambda_{\alpha(u)}$ in $H_1(Y, \Z)$. The proof of Lemma \ref{lem:central framings are equal} implies that $f_*(\lambda_u) = \varepsilon \lambda_{\alpha(u)}$.

For the inductive step, let $v_0, v_1, \ldots, v_k$ be the vertices along a bridge or a leg, with $v_0$ high-valency. Suppose we have established $f_*(\lambda_{v_i}) = \varepsilon \lambda_{\alpha(v_i)}$ for $1\leq i < k$. Recall that $H_1(Y,\Z) \cong \Z^s/ M\Z^s$, where $s$ is the number of vertices of $\Gamma$ and each $\lambda_v$ corresponds to a standard basis element of $\Z^s$. Since $v_i$ has degree two, this gives $0=m_{v_i} \lambda_{v_i} + \lambda_{v_{i+1}} + \lambda_{v_{i-1}}$ in $H_1(Y,\Z)$. Applying $f_*$ to both sides gives 
\[
0 = \varepsilon m_{\alpha(v_i)} \lambda_{\alpha(v_i)} + f_*(\lambda_{v_{i+1}}) + \varepsilon\lambda_{\alpha(v_{i-1})},
\]
where we used the inductive hypothesis and the fact that $\alpha$ is a weighted graph automorphism. On the other hand,
\[
0 = m_{\alpha(v_i)} \lambda_{\alpha(v_i)} + \lambda_{\alpha(v_{i+1})} + \lambda_{\alpha(v_{i-1})},
\]
which establishes $f_*(\lambda_{v_{i+1}}) = \varepsilon \lambda_{\alpha(v_{i+1})}$ and completes the proof.
\end{proof}

\section{Lens spaces}
\label{sec:lens spaces}
We now assume that $\Gamma$ has no high valency vertices, so that it is of the form 
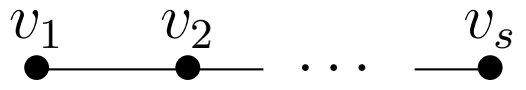
\begin{center}
\begin{tikzpicture}
        \node at (0,0) {$\bullet$};
    \node at (1,0) {$\bullet$};
    \node at (2,0) {$\cdots$};
    \node at (3,0) {$\bullet$};

    \node[above] at (0,0) {$v_1$};
    \node[above] at (1,0) {$v_2$};
    \node[above] at (3,0) {$v_s$};

    \draw (0,0) -- (1.5,0);
    \draw (3,0) -- (2.5,0);
\end{tikzpicture}
\end{center}
Write $m_i = m_{v_i}$. Then $Y(\Gamma)$ is the lens space $L(p,q)$ where $\frac{p}{q} = [-m_1, \ldots, -m_s]$. That $\Gamma$ is minimal implies that $p>q$ by Lemma \ref{lem:continued fractions}, so that if $p=2$ then the only lens space that appears is $L(2,1)$. The orientation preserving mapping class group of $L(2,1)$ is trivial, so we will assume $p>2$. Here $L(p,q)$ denotes the $-p/q$ surgery on the unknot. Replacing $q$ with $-q$ does not change the mapping class group classification below.

\begin{theorem}[{\cite[Theorem 3]{Bonahon_lens_spaces}}]
    For $p> 2$, the (orientation preserving) mapping class group of $L(p,q)$ is 
    \begin{itemize}
        \item $\Z/2 \oplus \Z/2$ if $q^2 \equiv 1 \mod p$ and $q\not \equiv \pm 1 \mod p$,
        \item $\Z/2$ otherwise
    \end{itemize}
\end{theorem}

Consider the diffeomorphism $\rho$ from
Lemma \ref{lem:diffeo acting by conjugation}. Its action on $H_1(Y;\Z)\cong\Z/p$ is multiplication by $-1$,
which is nontrivial since $p>2$; it acts on $\spinc$ structures by conjugation. Whenever the mapping class group is $\Z/2$, it is
generated by the class of $\rho$,
concluding the analysis in this case.

Consider the remaining case $q^2\equiv1\pmod p$ and
$q\not\equiv\pm1\pmod p$. It
follows from the first condition that the continued fraction is a palindrome, meaning $(m_1, \ldots, m_s) = (m_s, \ldots, m_1)$. Therefore there is a graph involution, denote it by $\alpha$. The plumbing diffeomorphism $f_\alpha$ exchanges
the two solid tori of the genus one Heegaard decomposition. It follows from the proof of \cite[Proposition 2]{Bonahon_lens_spaces} that $f_{\alpha}, \rho$ generate the mapping class group, concluding the analysis in this case.

\section{Relationships with the $d$-invariant}
\label{sec:relationships with d invt}

As usual, $\Gamma$ is a negative definite plumbing tree with $s$ vertices, ordered for convenience. In this section we consider several quantities extracted from $\Zhat$, $\Zhathat$, and the weighted graded root \cite{AJK}, and relate them to the $d$-invariant at a particular $\spinc$ structure. Our analysis of the lowest $q$-degrees of non-trivial terms in the weighted graded roots leads to a relation between the $d$-invariant from Heegaard Floer homology and the weighted graded root from \cite{AJK} for weakly elliptic plumbings in Theorem \ref{thm: Deltatil}. For rational plumbings, the relation holds for the $\Zhat$ invariant, see Theorem \ref{thm:til Delta for rational}.

For $k\in m+2\Z^s$ and $x\in \Z^s$, recall the following from \cite{AJK}: 
\begin{align*}
    \chi_k(x) &= -\frac{k\cdot x + \langle x, x\rangle}{2} & 
    \Delta_k &= - \frac{(k-Mu)^2 + 3s + \sum_v m_v}{4},\\
    \varepsilon_k(x) &= \Delta_k + 2\chi_k(x) + \langle x, u \rangle &
    F_{\Gamma,k}(x) &= \prod_v F_{\delta_v}((2Mx+k-Mu)_v) \\
    \Theta_k &=  \frac{k\cdot u - \langle u , u \rangle}{2} &
    \theta_k(x) &= \Theta_k + \langle x, u \rangle.
\end{align*}
Here, $\langle x,y \rangle = x \cdot M y$, $u= (1,1,\ldots, 1)$, $(k-Mu)^2 = (k-Mu) \cdot M^{-1} (k-Mu)$, and $\{F_n: \Z \to \frac{1}{2}\Z\}_{n\geq 0}$ is the admissible family of functions denoted $\widehat{F}$ in \cite[Definition 7.1]{AJK}, which is closely related to $\Zhat$. 

The \emph{weighted graded root} $R(\Gamma, [k])$ was introduced in \cite{AJK}. It is an infinite tree equipped with a \emph{height function} $\chi: \V \to d + \Z$ from its set of vertices to the $\Z$-coset in $\Q$ of some $d\in \Q$.  Each $\chi^{-1}(r)$ is finite, and the height function $\chi$ has a minimum value. We refer to vertices with minimal height as the \emph{bottom} of $R(\Gamma, [k])$. Moreover, each node of the graded root carries a \emph{weight}, a Laurent polynomial in variables $t$ and $q$. The weights depend on a choice of \emph{admissible family}, and in what follows we will use the admissible family $\widehat{F}$ from \cite[Definition 7.1]{AJK}.

We recall the required background on graded roots assigned to negative definite plumbings from \cite[Section 3]{Nem_On_the}; see also \cite[Section 3]{AJK}. For $n\in \Z$, let  
\[
S_n(\Gamma, k) = \{x\in \Z^s \mid \chi_k(x) \leq n \}
\]
be the $n$-sublevel set of $\chi_k$. That $\Gamma$ is negative definite implies that each $S_n(\Gamma,k)$ is finite. Consider the $1$-dimensional CW complex with vertices $S_n(\Gamma, k)$ and an edge connecting $x, x'$ whenever $x' = x \pm e_i$ for some $1\leq i \leq s$, with $e_i$ denoting the $i$-th standard basis vector. We continue to denote this CW complex by $S_n(\Gamma,k)$, and write $x\in S_n(\Gamma, k)$ to mean that $x$ is a $0$-cell. Define the  graph $R(\Gamma, k)$ to have vertices given by connected components of $S_n(\Gamma,k)$ over all $n$, with the height (or grading) of a connected component $C\subset S_n(\Gamma,k)$ to be $n$. There is an edge between two vertices if and only if their heights differ by $1$ and one is contained in the other. The weight of the vertex corresponding to the connected component $C$ is given by
\[
\sum_{x\in C \cap \Z^s} F_{\Gamma,k}(x) t^{\theta_k(x)} q^{\varepsilon_k(x)},
\]
where we write $x\in C\cap \Z^s$ to mean that the sum is over $0$-cells. If $k' = k +2Mx$ is another representative for the $\spinc$ structure $[k]$, then by \cite[Proposition 5.4]{AJK}, $R(\Gamma,k)$ and $R(\Gamma,k')$ differ only by a grading shift. While a grading normalization is used in \cite{AJK} to make the weighted graded root independent of the representative of $[k]$, we will not need this. 

The series $\Zhat_k(q)$ and $\Zhathat_k(t,q)$ are
\[
\Zhat_k(q) = \sum_{x\in \Z^s} F_{\Gamma,k}(x)  q^{\varepsilon_k(x)}, \ \ \ \Zhathat_k(t,q) = \sum_{x\in \Z^s} F_{\Gamma,k}(x) t^{\theta_k(x)} q^{\varepsilon_k(x)},
\]
and we often denote these by $\Zhat_k$ and $\Zhathat_k$.

\begin{definition}
    Let $\Deltatil_k$ be the minimal power of $q$ appearing at the bottom of the weighted graded root for $(\Gamma, [k])$. All weights at the bottom may be zero, in which case set $\Deltatil_k := \infty$. 
Let $\Deltahat_k$ and $\Deltahathat_k$ denote the lowest power of $q$ appearing in $\Zhat_k$ and $\Zhathat_k$, respectively (if one is $0$, then the corresponding quantity is defined to be $\infty$).  
\end{definition}

    Note that $\Deltahat_k = \Deltahat_{-k}$ and $\Deltahathat_k = \Deltahathat_{-k}$, which both follow from $\Zhathat_k(t,q) = \Zhathat_{-k}(t^{-1},q)$ \cite[Corollary 8.2]{AJK}. However, $\Deltatil_k \neq \Deltatil_{-k}$ in general. To see this, consider a single vertex with framing $-3$. Direct calculation shows that $\Deltatil_1 = \infty$ while $\Deltatil_{-1}=\frac{1}{3}$.

    Let $\K := -m-2u$ be the canonical characteristic vector. Although $\Deltatil_k$ is in general not a diffeomorphism invariant of $(Y,[k])$, as the preceding example demonstrates, the quantity $\Deltatil_{-\K}$ is an invariant of $Y$ by examining how $[-\K]$ transforms under Neumann moves \cite[Equations (5) and (6)]{AJK} and invariance of the weighted graded root. 
    Our results relate $\Deltatil_{-\K}$ to $d_{\K} = d_{-\K}$ for \emph{rational} and \emph{weakly elliptic} plumbings, and we refer the reader to \cite[Section 6]{Nem_On_the} for a discussion of these (disjoint) classes. The equality $\Deltahat_{-\K} = -d_\K + \frac{1}{2}$ for rational or weakly elliptic plumbings which represent \emph{Seifert} manifolds (other than $S^3$) follows from the discussion in \cite[Remark 7.2]{Delta_invts}. We expand the class of manifolds, dropping the Seifert assumption, but instead consider the  quantity $\Deltatil_{-\K}$ which is extracted from the polynomial weights in the graded root rather than  their limit $\Zhathat$. While $\Deltahathat_k \leq \Deltahat_k$  in general, strict inequality may hold due to cancellation at $t=1$ as in \cite[Example 6.2]{Delta_invts}. We show that considering $\Deltatil_{-\K}$ gives a more precise relationship with $d_\K= d_{-\K}$, even in the non-Seifert case.

\begin{lemma}
\label{lem:Delta -k}
We have $\Delta_{-\K}  = -\frac{\K^2 +s}{4} + \frac{1}{2}$. If $\Gamma$ is rational or weakly elliptic then $\Delta_{-\K} = -d_\K + \frac{1}{2}$. 
\end{lemma}

\begin{proof}
     \begin{align*}
 \Delta_{-\K} &=
- 
\frac{\K^2 + 2 \K \cdot u + \sum_v (m_v + \delta_v) + 3s+\sum_v m_v}{4}\\
&=-
\frac{\K^2 - 2 \sum_v (m_v + 2) + \sum_v (m_v + \delta_v) + 3s+\sum_v m_v}{4}\\
&=
-
\frac{\K^2 -4s + 2(s-1) + 3s}{4}\\
&= -\frac{\K^2 +s}{4} + \frac{1}{2},
    \end{align*}
   where for the third equality we use that $\sum_v \delta_v = 2(s-1)$. The second statement follows from \cite[Theorem 8.3]{Nem_On_the}, since $  d_\K = \frac{\K^2+s}{4}$.
\end{proof}

Set $\vec{0} := (0,0,\ldots, 0)$. Given $x\in \Z^{s}$, write $x\geq \vec{0}$ if 
   $ x\in \Z^{s}_{\geq 0}$ (common terminology is that $x$ is an \emph{effective cycle}) and $x >\vec{0} $ if $x\geq \vec{0}$ and $x\neq \vec{0}$. A plumbing is rational (resp. weakly elliptic) if and only if the left-hand (resp. right-hand) side of \eqref{eq:rational weakly elliptic} holds
   \begin{equation}
       \label{eq:rational weakly elliptic}
       \min_{x>0} \chi_\K(x) \geq 1 \hskip5em 
       \min_{x>0} \chi_\K(x) = 0.
   \end{equation}
As mentioned in \cite[Remark 6.6 (a)]{Nem_On_the}, $\Gamma$ is rational or weakly elliptic if and only if $\min \chi_{\K} = 0$, and these plumbings can also be characterized by their graded roots at $\K$.  Note that $\K$ is denoted by $K$ in \cite{Nem_On_the}.

 In what follows, for $v\in \V(\Gamma)$ and $x\in \Z^s$, we often write $x_v$ to be the entry of $x$ corresponding to $v$, and similarly we will write $e_v$ for the corresponding standard basis vector. We will often use the following identities, which are easily verified.
\[
Mu = m+ \delta, \ \ \ \chi_k(x+y) = \chi_k(x) + \chi_k(y) - \langle x, y\rangle, \ \ \   \chi_{\K}(u) =  \chi_{\K}(e_v) =  1.
\]

\begin{lemma}
\label{lem:chi for rational}
If $\Gamma$ is rational and minimal, then $\chi_\K(x) \geq 0$ for all $x\in \Z^s$, and $\chi_\K(x) = 0$ if and only if $x = \vec{0}$.
\end{lemma}

\begin{proof}
    The first statement follows from \cite[Theorem 6.3]{Nem_On_the}. To establish the second statement, we first show that $m_v \leq -2$ for each $v\in \V(\Gamma)$. Since $\Gamma$ is negative definite, this is equivalent to showing that no vertex has framing $-1$. For any $v\in \V(\Gamma)$, we have
    \[
\chi_{\K}(u + e_v) = 2 - (m_v + \delta_v) >0,
    \]
    where the inequality follows from \eqref{eq:rational weakly elliptic}. If $m_v=-1$ then $\delta_v <3$, contradicting minimality. Finally, suppose that $x\in \Z^s$ satisfies $\chi_\K(x) = 0$. Write $x = x' - x''$ where $x', x'' \geq \vec{0}$ and $x_v' x_v'' =0$ for all $v$. Then 
    \[
0 = \chi_\K(x) = \chi_\K(x') + \chi_\K(-x'') + \langle x', x''\rangle = \chi_\K(x') + \chi_\K(x'') + \K\cdot x'' + \langle x', x''\rangle.
    \]
    Note that $\chi_\K(x'), \chi_\K(x'') \geq 0$ by rationality, and at least one must be strictly positive if $x\neq \vec{0}$ by \eqref{eq:rational weakly elliptic}. Also, $\langle x', x''\rangle \geq 0$. Finally, $\K\cdot x'' \geq 0$ since $m_v\leq -2$ for all $v$. This completes the proof.  
\end{proof}

\begin{theorem}
\label{thm:til Delta for rational}
    If $\Gamma$ is rational and does not represent $S^3$, then $\Deltahat_{-\K} = \Deltatil_{-\K} = -d_\K + \frac{1}{2}$.
\end{theorem}

\begin{proof}
 The characterization of rational plumbings in \cite[Theorem 6.3]{Nem_On_the} shows that rationality is preserved under Neumann moves. Since $\Deltatil_{-\K}$ is unchanged under Neumann moves,  we may assume that $\Gamma$ is minimal. We first establish the second equality. Lemma \ref{lem:chi for rational} implies that in the graded root for $\K$, the sublevel set at height $0$ consists only of $\vec{0}$. Since $\chi_k(x) = \chi_{-k}(-x)$ for all $k$ and $x$, the same is true for the $0$-sublevel set for $-\K$. Since $-\K-Mu = m + 2u - m - \delta = 2u-\delta$, \cite[Equation (35)]{AJK} yields
    \[
F_{\Gamma,-\K}(\vec{0}) = \prod_v F_{\delta_v}((2u-\delta)_v) = 2^{-h} \neq 0,
    \]
    where $h$ is the number of high-valency vertices in $\Gamma$.
    We also have 
  \[
\varepsilon_{-\K}(\vec{0}) = \Delta_{-\K} = -d_\K + \frac{1}{2}
\]
 by Lemma \ref{lem:Delta -k}.

    We now establish $\Deltahat_{-\K} = \Deltatil_{-\K}$. Observe that 
\begin{equation}
\label{eq:q power calculation}
    \varepsilon_{-\K}(x) = \Delta_{-\K} + \chi_{-\K}(x) +\chi_{-\K}(x-u) -1
\end{equation}
    for any $x\in \Z^s$, since $\chi_{-\K}(x-u) = \chi_{-\K}(x) + 1 + \langle x , u \rangle$.  We may assume that $\Gamma$ is minimal. Suppose $x\in \Z^s$ satisfies $\varepsilon_{-\K}(x) \leq \Delta_{-\K}$. Then $\chi_{-\K}(x) + \chi_{-\K}(x-u) \leq 1$, so equality must hold and $\chi_{-\K}(x)=0$ or $\chi_{-\K}(x-u)=0$. Lemma \ref{lem:chi for rational}  implies that $x= \vec{0}$ or $x=u$. If $x=u$ then $1= \chi_{-\K}(u) = \chi_{\K}(u) + \K \cdot u  = 1 + \K \cdot u$, so $\K=\vec{0}$ since each $m_v\leq -2$ as in the proof of Lemma \ref{lem:chi for rational}. Then 
    \[
F_{\Gamma, -\K}(u) = \prod_v F_{\delta_v}((Mu)_v) = (-1)^{\sum_v \delta_v} \prod_v F_{\delta_v}((-Mu)_v) = F_{\Gamma,-\K}(\vec{0}),
    \]
    where we use that $F_n$ satisfies \cite[Property (A3)]{AJK} and that $\sum_v \delta_v$ is even. As above, $F_{\Gamma,-\K}(\vec{0}) \neq 0$, showing that the contributions from $\vec{0}$ and $u$ cannot cancel. 
\end{proof}

\begin{remark}
    For $Y=S^3$, direct calculation shows $\Deltahat_{-\K} = \Deltatil_{-\K} = - \frac{1}{2}$ while $d_\K = 0$.
\end{remark}

We now discuss weakly elliptic plumbings. Set $S_0 = S_0(\Gamma,-\K)$, and let $C_0 \subset S_0$ be the connected component containing $\vec{0}$.

\begin{lemma}
    \label{lem:<x,u> for w.e.}
    If $\Gamma$ is weakly elliptic then $\langle x, u \rangle \geq -1$ for all $x\in S_0$. If $\Gamma$ is weakly elliptic and minimal then $\langle x, u \rangle > 0$ for all $x\in C_0 \setminus \{\vec{0}\}$.
\end{lemma}

\begin{proof}
   For the first statement, \[
\chi_{-\K}(x-u) = \chi_{-\K}(x) + \chi_{-\K}(-u) + x\cdot M u
 = 1 + \langle x, u \rangle,
    \]
    where we used that $\chi_{-\K}(-u) = \chi_\K(u) = 1$. The statement follows since $\chi_{-\K}(y) \geq 0$ for all $y\in \Z^s$.

    The second statement is more involved. Fix $x\in C_0 \setminus \{\vec{0}\}$. It follows from \cite[Theorem 6.1 (c)]{Nem_On_the} that $x\geq \vec{0}$ (note, we are considering $-\K$, which explains the reversed inequality from \cite[Theorem 6.1 (c)]{Nem_On_the}). Let $\Gamma_x$ be the subgraph induced by all $v\in \V(\Gamma)$ with $x_v\neq 0$. Let $G_1, \ldots, G_r$ be the connected components of $\Gamma_x$, and for $1\leq i \leq r$ write $y_i$ to be the restriction of $x$ to $G_i$, extended by $0$ to the entries not in $G_i$. We have $x= y_1 + \cdots + y_r$, and moreover 
    \[
\chi_{-\K}(x) = \chi_{-\K}(y_1) + \cdots + \chi_{-\K}(y_r)
    \]
    since $\langle y_i, y_j \rangle = 0$ if $i\neq j$.  Weak ellipticity implies that $\chi_{-\K}(y_i) \geq 0$, so in fact each $\chi_{-\K}(y_i) =0$.

    Next, fix some $1\leq i \leq r$ and set $G = G_i$, $y= y_i$. It suffices to show that $\langle y, u \rangle >0$. View $G$ as a plumbing tree. It is negative definite, since its matrix $M^G$ is the principal submatrix of $M$ obtained by keeping the rows and columns corresponding to vertices in $G$.  For ease of notation we write $\Z^\Gamma$ and $\Z^G$ to denote the lattices corresponding to $\Gamma$ and $G$. There is a natural inclusion $\Z^G \hookrightarrow \Z^\Gamma$, obtained by extending by $0$ the entries corresponding to vertices not in $G$ and denoted $z\mapsto z'$, and a natural projection $\Z^\Gamma \to \Z^G$  denoted $z\mapsto \b{z}$.
    
     Let $\K^G$ be the canonical characteristic vector of $G$, and note that $\K^G = \b{\K}$.  For any $z\in \Z^G$ and any characteristic vector $k\in m+2\Z^\Gamma$, we have 
    \begin{equation}
    \label{eq:two chis}
\chi_{\b{k}}(z) = \chi_{k}(z').
    \end{equation}
    
    {\bf Claim 1:} $G$ is rational.  For any $z\in \Z^G$, $z>0$, \eqref{eq:two chis} and \eqref{eq:rational weakly elliptic} imply 
 $\chi_{\K^G}(z) = \chi_{\K}(z') \geq 0$. Therefore $G$ is either rational or weakly elliptic. If $G$ is weakly elliptic, we may choose $z\in \Z^G$, $z>0$ with $\chi_{\K^G}(z) = \chi_\K(z') = 0$ and such that $\sum_{v\in \V(G)} z_v$ is maximal among all such $z$ (that $M^G$ is negative definite implies this set is finite). 
 For $v\in \V(G) \subset \V(\Gamma)$, recall that $\b{e}_v$ is the restriction of the standard basis vector $e_v \in \Z^\Gamma$ to $\Z^G$.  By maximality, 
 \[
0 < \chi_{\K^G}(z + \b{e}_v) = 1 - \langle z, \b{e}_v \rangle^G,
 \]
 where the superscript $G$ indicates that the pairing is with respect to $G$. Therefore each $\langle z, \b{e}_v \rangle^G \leq 0$. We have 
 \[
 \langle z, z \rangle^G = \sum_{v\in \V(G)} z_v \langle z, \b{e}_v \rangle^G <0,
 \]
 so there is some $v\in \V(G)$ with $\langle z, \b{e}_v \rangle^G<0$. Therefore $\langle \b{y}, z \rangle^G <0$ since $\b{y}_u > 0$ for each $u\in \V(G)$. Moreover, $
\chi_{\K^G}(-\b{y}) = \chi_{-\K^G}(\b{y}) = \chi_{-\K}(y) = 0$, but then 
\[
\chi_\K(z'-y) = \chi_{\K^G}(z-\b{y}) = \langle z, \b{y} \rangle^G < 0,
\]
contradicting $\min \chi_\K = 0$.

Next, for $v\in \V(G)$, let $\delta_G(v)$ be the degree of $v$ in $G$ and  $\delta(v)$ be the degree of $v$ in $\Gamma$. 
{\bf Claim 2:} any $-1$ framed vertex $v$ in $G$ satisfies $\delta_G(v)\leq 2$. Otherwise, if $a, b, c$ are three of its neighbors, then 
\begin{align*}
\chi_{\K^G}(2\b{e}_v + \b{e}_a + \b{e}_b + \b{e}_c) &= 2\chi_{\K^G}(\b{e}_v) - \langle \b{e}_v, \b{e}_v \rangle^G + \chi_{\K^G}(\b{e}_a +\b{e}_b+\b{e}_c) - \langle 2\b{e}_v, \b{e}_a +\b{e}_b+\b{e}_c\rangle^G \\
&= 2 + 1 + 3 - 6 = 0,
\end{align*}
 contradicting rationality.

Set $u_G = \sum_{v\in \V(G)} e_v \in \Z^\Gamma$ and 
\[
b_G = \langle y, u - u_G \rangle =  \sum_{\substack{v\in \V(G), w\not\in \V(G)\\ v \text{ is adjacent to } w}} y_v.
\] 
{\bf Claim 3:}  $b_G\geq 2$. Since $\chi_{-\K}(y) = 0$, we have  $\sum_{v\in \V(G)} (m_v+2) y_v = - \langle y, y \rangle  > 0$, so there must be $v\in \V(G)$ with $m_v= -1$. Then $\chi_{-\K}(e_v) = 0$. Moreover, minimality of $\Gamma$ implies that $\delta(v)\geq 3$, while the previous step says $\delta_G(v) \leq 2$. It follows that $b_G \geq 1$. If $b_G = 1$, then there is exactly one edge leaving $G$, its endpoint in $G$ is $v$, and $y_v = 1$. It follows that $\delta_G(v) = 2$, and we let $a$ and $b$ denote its two neighbors in $G$. Then
\[
\chi_{-\K}(y+e_v) = - \langle y, e_v \rangle= 1 - y_a - y_b \leq -1,
\]
contradicting that $\Gamma$ is weakly elliptic. Therefore $b_G \geq 2$.

For the final step, recall that $\chi_\K( u_G) = 1$. Then 
\[
0 \leq \chi_{-\K}(y-u_G) = 1 + \langle y, u_G \rangle,
\]
so $\langle y, u \rangle = \langle y, u_G \rangle + b_G \geq 1$, completing the proof.
\end{proof}

\begin{theorem}
\label{thm:til Delta for weakly elliptic}
    If $\Gamma$ is weakly elliptic then $\Deltatil_{-\K} \in \{-d_\K - \frac{1}{2} , -d_\K + \frac{1}{2} \}$.
   
\end{theorem}

\begin{proof}

This is equivalent to $
\Delta_{-\K}-1 \leq \Deltatil_{-\K} \leq \Delta_{-\K}$ by Lemma \ref{lem:Delta -k} and the fact that $\Deltatil_k - \Delta_k \in \Z$ for any characteristic vector $k$ with $\Deltatil_k<\infty$. We may assume that $\Gamma$ is minimal as in the proof of Theorem \ref{thm:til Delta for rational}. 
The inequality $\Delta_{-\K}-1 \leq \Deltatil_{-\K}$ follows from Lemma \ref{lem:<x,u> for w.e.}, since 
\[
\varepsilon_{-\K}(x) = \Delta_{-\K} +\langle x, u\rangle \geq \Delta_{-\K} - 1
\]
for any $x\in S_0$.
For the second inequality, the weight corresponding to $C_0$ is 
  \[
F_{\Gamma, -\K}(\vec{0})t^{\theta_{-\K}(\vec{0})} q^{\Delta_{-\K}} + \sum_{x\in C_0\setminus \{\vec{0}\}} F_{\Gamma, -\K}(x) t^{\theta_{-\K}(x)}q^{\varepsilon_{-\K}(x)}
  \]
  where $F_{\Gamma, -\K}(\vec{0}) \neq 0$ as in the proof of Theorem \ref{thm:til Delta for rational}. The second statement in Lemma \ref{lem:<x,u> for w.e.} implies that any $x\in C_0\setminus \{\vec{0}\}$ has $q$-power $\varepsilon_{-\K}(x) >  \Delta_{-\K}$, so its contribution cannot cancel with the contribution from $\vec{0}$.
\end{proof}

\begin{remark}
    Theorems \ref{thm:til Delta for rational} and \ref{thm:til Delta for weakly elliptic} also hold if we consider the minimal $q$-power at the bottom of the weighted graded root for $(\Gamma, -\K)$ at $t=1$.
\end{remark}

\begin{proposition}
    If $\Gamma$ is rational or weakly elliptic, then $\Deltatil_{-\K} \leq \Deltahathat_{-\K} \leq \Deltahat_{-\K}$. 
\end{proposition}

\begin{proof}
    It is clear that the second inequality holds for any negative definite plumbing. For the first inequality, it follows from \eqref{eq:q power calculation} and
    $\min\chi_{-\K}=0$ that if $x\notin S_0$ then
    $\chi_{-\K}(x)\geq 1$ and $
    \varepsilon_{-\K}(x)\geq \Delta_{-\K}$.
    If $Y\neq S^3$, Lemma \ref{lem:Delta -k}
    and Theorems \ref{thm:til Delta for rational} and
    \ref{thm:til Delta for weakly elliptic} imply
    $\Deltatil_{-\K}\leq\Delta_{-\K}$. Thus no lattice point
    outside $S_0$ contributes a term of $q$-degree strictly less
    than $\Deltatil_{-\K}$, proving the first inequality. If $Y=S^3$ then all three quantities are equal to $-\frac{1}{2}$.

\end{proof}

We present some examples. Computations were done using the program \cite{program}.

\begin{example}
\label{ex:cancellation example}
     
   Consider the following weakly elliptic plumbing, which also appears in \cite[Example 6.4]{Delta_invts}.
   \begin{center}
        \begin{tikzpicture}[scale=.6]
    \draw
        (-1.5,1) -- (0,0) -- (2,0) -- (3.5,1)
        (-1.5,-1) -- (0,0)
        (2,0) -- (3.5,-1);

    \node at (-1.5,1) {$\bullet$};
    \node at (0,0) {$\bullet$};
    \node at (-1.5,-1) {$\bullet$};
    \node at (2,0) {$\bullet$};
    \node at (3.5,1) {$\bullet$};
    \node at (3.5,-1) {$\bullet$};

    \node[above] at (-1.5,1) {$-2$};
    \node[above] at (0,0) {$-5$};
    \node[below] at (-1.5,-1) {$-3$};
    \node[above] at (2,0) {$-1$};
    \node[above] at (3.5,1) {$-3$};
    \node[below] at (3.5,-1) {$-3$};
\end{tikzpicture}
    \end{center}
 The lowest nonempty sublevel set $S_0$ has $3$ connected components with  weights $
-\frac{1}{4}tq^{1/2}, \ \frac{1}{4}tq^{1/2}, \ 0$, so $\Deltatil_{-\K}  = \frac{1}{2} = -d_\K + \frac{1}{2}$. However, in the limit, the terms with $q^{1/2}$ cancel. Indeed, $\Deltahathat_{-\K} = \Deltahat_{-\K} = \frac{5}{2}$. This shows that the weighted graded root can give better bounds than the leading exponent of $\Zhat$ or of $\Zhathat$.

\end{example}

\begin{example}
\label{ex:Deltatil drops}
The following is a weakly elliptic plumbing with $\Deltatil_{-\K} = -d_\K - \frac{1}{2}$, showing that both cases in Theorem \ref{thm:til Delta for weakly elliptic} can occur. Indeed, there are three bottom nodes in the weighted graded root with weights $-\frac{1}{2}q^{-3/4}, \frac{1}{4}tq^{1/4}, 0$, and $d_\K = \frac{1}{4}$.
\begin{center}
\begin{tikzpicture}[scale=.6]
    \draw
        (-3,1) -- (-1.5,1) -- (0,0) -- (2,0) -- (3.5,1)
        (-1.5,-1) -- (0,0)
        (2,0) -- (3.5,-1);

    \node at (-3,1) {$\bullet$};
    \node at (-1.5,1) {$\bullet$};
    \node at (0,0) {$\bullet$};
    \node at (-1.5,-1) {$\bullet$};
    \node at (2,0) {$\bullet$};
    \node at (3.5,1) {$\bullet$};
    \node at (3.5,-1) {$\bullet$};

    \node[above] at (-3,1) {$-2$};
    \node[above] at (-1.5,1) {$-2$};
    \node[above] at (0,0) {$-2$};
    \node[below] at (-1.5,-1) {$-2$};
    \node[above] at (2,0) {$-2$};
    \node[above] at (3.5,1) {$-2$};
    \node[below] at (3.5,-1) {$-4$};
\end{tikzpicture}
\end{center}
\end{example}

The proofs of Theorems \ref{thm:til Delta for rational} and \ref{thm:til Delta for weakly elliptic} use the weight of the zero vector. 

\begin{definition}
\label{def:Deltatil prime}
    For a weakly elliptic plumbing, there is a distinguished bottom node in the graded root corresponding to the connected component $C_0 \subset S_0$ which contains $\vec{0}$, and we let $\Deltatil_{-\K}'$ denote the minimal power of $q$ appearing in the weight of this node. 
\end{definition}

For rational plumbings, there is exactly one bottom node in the  graded root by \cite[Theorem 6.3]{Nem_On_the}, so we do not get anything new.
Note that in Example \ref{ex:Deltatil drops}, $\Deltatil_{-\K} = -\frac{3}{4}$, while $\Deltatil_{-\K}' = \frac{1}{4} = -d_\K + \frac{1}{2}$.

The equality $\Deltahat_\K = -\frac{\gamma(Y)}{4} + \frac{1}{2}$ was established in \cite[Theorem 1.1]{Delta_invts} for Seifert manifolds, where $\gamma(Y)$ is a topological invariant that may be computed as $\gamma(Y) = \K^2 + s$ for any negative definite plumbing representing $Y$.  
The authors also show that equality fails in general. Replacing $\Deltahat$ by $\Deltahathat$ may repair the equality in some examples \cite[Example 6.2]{Delta_invts} but not always \cite[Example 6.4]{Delta_invts}. Note that if $\Gamma$ is rational or weakly elliptic, then $\gamma(Y) = 4 d_\K$. In the weakly elliptic case, we may use $\Deltatil'_{-\K}$ to have a more precise relationship with $d_\K$.

\begin{theorem} \label{thm: Deltatil}
    If $\Gamma$ is weakly elliptic then $\Deltatil_{-\K}' = -d_\K + \frac{1}{2}$. 
\end{theorem}

\begin{proof}
    We first show that $\Deltatil_{-\K}'$ is preserved by Neumann moves.    Let $\Gamma'$ be obtained from $\Gamma$ by a Neumann move, with $\vert \V(\Gamma')\vert = s+1 = \vert\V(\Gamma)\vert + 1$.
    Write $M'$, $\K'$, and $\chi_{-\K'}$ for the plumbing matrix, canonical characteristic vector, and height function for $\Gamma'$, respectively. Recall the maps $\alpha$ from \cite[Equations (5) and (6)]{AJK} as well as the maps $\pi^*$ from \cite[Equations (19) and (21)]{AJK} inducing isomorphisms of weighted graded roots in \cite[Theorem 5.9]{AJK}.
    For the type (a) move this is immediate since $\pi^*(\vec{0}) = \vec{0}$ and $\alpha(-\K) = - \K'$. For the type (b) move, $\pi^*(\vec{0}) = \vec{0}$ and $\alpha(-\K) = -\K' + 2 M' e_0$, with $e_0\in \Z^{s+1}$ the standard basis vector corresponding to the new vertex. Since $\chi_{-\K'}(e_0) = \chi_{-\K'}(\vec{0}) = 0$,  $e_0$ and $\vec{0}$ are in the same component of $S_0(\Gamma', -\K')$, showing that $\Deltatil_{-\K}'$ is preserved by the type (b) move as well.
    
    We may now assume that $\Gamma$ is minimal, and the statement follows from Lemma \ref{lem:<x,u> for w.e.}. 
\end{proof}

\bibliographystyle{amsalpha}
\bibliography{main}

\end{document}